\documentclass[10pt]{amsart}
\usepackage{amssymb, latexsym}
\usepackage{hyperref}
\usepackage{mathrsfs} 

\usepackage{backref}

\allowdisplaybreaks

\def\XXint#1#2#3{{\setbox0=\hbox{$#1{#2#3}{\int}$} \vcenter{\hbox{$#2#3$}}\kern-.5\wd0}}
 
\renewcommand{\phi}{\varphi}
\renewcommand{\bar}[1]{\overline{#1}}

\newcommand{\D}{\mathcal  D}

\newcommand{\bfg}{{\bf g}}

\newcommand{\bfn}{{\bf n}}

\newcommand{\bfv}{{\bf v}}

\newcommand{\bfx}{{\bf x}}
\newcommand{\bfy}{{\bf y}}

\newcommand{\bfG}{{\bf G}}

\newcommand{\barz}{{\bar z}}
\newcommand{\barbfv}{{\bar\bfv}}

\let\Re=\undefined\DeclareMathOperator*{\Re}{Re}
\let\Im=\undefined\DeclareMathOperator*{\Im}{Im}

\theoremstyle{plain}
\newtheorem{theorem}{Theorem}

\newtheorem{lemma}[theorem]{Lemma}

\theoremstyle{definition}

\newtheorem{remark}[theorem]{Remark}

\newcounter{smalllist}

\numberwithin{equation}{section} \numberwithin{theorem}{section}
\begin{document}

 \title[The higher order integrability of  fluid free boundary problems]{
 The higher integrability of  fluid free boundary problems}
\author{Sijue Wu
}
\address{Department of Mathematics, University of Michigan, Ann Arbor, MI}

\thanks{Financial support in part by NSF grants DMS-1764112.}

\begin{abstract}
We study a class of fluid free-boundary problems that includes self-gravitating fluid bodies and gravity water waves. We introduce a systematic procedure for constructing hierarchies of energy functionals that makes  the underlying symmetries and cancellations transparent. The construction is sufficiently flexible to incorporate physical effects such as vorticity,  fixed bottom boundaries, and surface tension. We prove quartic integrability near the circular equilibrium for the two-dimensional incompressible, irrotational, self-gravitating free-boundary problem.  We also establish quartic integrability for three-dimensional irrotational gravity water-wave flows that are effectively two-dimensional.

\end{abstract}

\maketitle
\S. Introduction.

The main challenges in the study of fluid free boundary problems lie in the fact that the domain occupied by the fluid is not known a priori and evolves as part of the solution, and the governing equations are  nonlinear. Searching for hidden structures that weaken nonlinear interactions and finding new conservation laws or almost conservation laws play important roles in the study of the long-time dynamics.  

In this paper, we introduce a systematic procedure for constructing a hierarchy of energy functionals for a broad class of fluid free-boundary problems. The construction makes  the relevant symmetries and cancellations readily identifiable and can accommodate physical effects such as vorticity, fixed bottom boundaries, and surface tension, and applies to fluids in arbitrary spatial dimensions.

We illustrate the procedure for two principal examples: the two-dimensional incompressible self-gravitating fluid free boundary problem and the three-dimensional gravity water wave problem. 
Both  are governed by the incompressible Euler equation defined on moving domains convected by the velocity.   We begin with the quasilinear equation obtained by commuting a material derivative to the momentum equation and the associated energy functional. Repeatedly commuting with the material derivative then produces a sequence of quasilinear equations and corresponding energy functionals. 
Applying integration by parts to these functionals then reveals surprising symmetric structures in these free boundary problems. 

In the irrotational setting, for perturbations near the circular equilibrium for the first problem, or for three dimensional gravity water-wave flows that are effectively two-dimensional, in the sense that the gradients of the relevant physical quantities satisfy a coplanarity condition,
a direct examination of the underlying symmetry shows that the time derivatives of the associated energy functionals are quartic at the leading order. At every level of the material-derivative hierarchy, the quadratic nonlinearities of the original equations are absent from the energy evolution: the time derivative of each energy begins at quartic order. The absence of lower-order energy growth is the first manifestation of a higher-order integrability structure. Further symmetry analysis allows the leading quartic terms to be written as time derivatives of appropriate quartic correction functionals. 
Subtracting these corrections from the original energies produces modified energies whose time derivatives are quintic at the leading order.

We call this property  quartic integrability. The energy identities can be derived in greater generality to incorporate vorticity, fixed bottom boundaries, and surface tension; and in the three-dimensional case, without the coplanarity condition.  These identities may be useful in studying how such effects influence long-time behavior near the equilibria.

\subsection{Historical context and relation to earlier work}
 
 The quartic integrability of two-dimensional irrotational gravity water waves has precedents in the analysis of resonant interactions. Dyachenko and Zakharov \cite{zd} and Craig and Worfolk \cite{cw} showed formally that the two-dimensional periodic irrotational gravity water-wave equations have no three-wave resonant interactions and that the four-wave interaction coefficients vanish on the nontrivial resonant manifold. Building on \cite{zd, cw, cs2}, Berti, Feola, and Pusateri \cite{bfp}  proved existence on a time interval of order $\epsilon^{-3}$ for sufficiently small and smooth initial data of size $\epsilon$ for the two-dimensional irrotational gravity water-wave equations in the periodic setting. In \cite{wu5}, Wu constructed a hierarchy of energy functionals whose time derivatives begin at quintic order and used this hierarchy to give another proof of an $O(\epsilon^{-3})$-time existence result for the same problem in both the non-periodic and periodic settings. Deng, Ionescu, and Pusateri \cite{dip} also established an $O(\epsilon^{-3})$-time existence result. 
 
 The use of material derivatives to construct energy hierarchies appeared in \cite{wu5}. The related construction there \cite{wu5} relies crucially on conformal mapping, which makes its extension to other models difficult. The present approach retains material differentiation as its organizing principle and identifies the relevant symmetries and correction functionals primarily through integration by parts. This  broadens the range of physical settings in which the method can be applied. We note that the method here  would yield the same energy  functionals as in \cite{wu5} when applied to the two-dimensional irrotational water waves. The results here concern the structure of the energy identities; obtaining quantitative long-time existence conclusions for the new settings additionally requires appropriate estimates. 
 
 In \cite{wu3,  bmsw}, the cubic integrability of the two-dimensional irrotational water wave problem and self-gravitating fluid free boundary problem were demonstrated through a two steps transformation that transforms away the quadratic nonlinearities in the original equations. In \cite{wu4} applying analogous transformations left an additional quadratic term which is consistent with the coplanarity condition in this paper. In \cite{gms} the method of space-time resonance were employed in the study of cancellations in the quadratic nonlinearity in the 3d irrotational water waves, and in \cite{hit}, the method of modified energies were used to demonstrate cancellations in the quadratic nonlinearities for the 2d irrotational water waves.
 As mentioned earlier, in the material derivatives hierarchy of energy functionals in this paper, no transformations or modifications are necessary to exhibit cancellations in the quadratic nonlinearities in these problems.
 
  \subsection{Organization of the paper}
  \S\ref{self-gravity}, we study the two-dimensional incompressible self-gravitating free-boundary problem. We derive the general energy identities, construct the quartic correction functionals, and analyze the gravitational contributions near the circular equilibrium. We also give explicit modified energy identities at the first two levels of the hierarchy. In \S\ref{3dwater}, we derive the corresponding hierarchy for three-dimensional gravity water waves and establish quartic integrability for irrotational flows satisfying the coplanarity condition. The basic identities used in the constructions are collected at the end of the respective sections. 
  
  \section{The self-gravitating fluid free boundary problem in two space dimensions}\label{self-gravity}
\subsection{The Main Equations}\label{main equations}

The motion of a self-gravitating  incompressible  fluid in a domain surrounded by vacuum in two space dimensions, neglecting surface tension, is described by 

\begin{align}\label{main eq}
\begin{cases}
\bfv_{t}+(\bfv\cdot\nabla)\bfv=-\nabla P-\nabla\phi\quad&\mbox{in}\quad \Omega(t),t\geq0,\\
\textrm{div}\,\bfv=0,
\quad &\mbox{in}\quad \Omega(t), t\geq0,\\
P=0\quad &\textrm{on}\quad \partial\Omega(t),
\end{cases}
\end{align}
where the self-gravity Newtonian potential $\phi$ satisfies

\begin{equation}\label{Poisson eq}
\begin{cases}
\Delta\phi=2\pi\chi_{\Omega(t)},\\
\nabla\phi(\bfx)=\int_{\Omega(t)}\frac{\bfx-\bfy}{\left|\bfx-\bfy\right|^{2}}dA(\bfy).
\end{cases}
\end{equation}

Identifying  $(x,y)$ with its complex counterpart $x+iy$, writing $\bfv=v_1+iv_2$, $\barbfv=v_1-iv_2$, and letting $2\partial_z=\partial_x-i\partial_y$, $2\partial_{\bar z}=\partial_x+i\partial_y$, we can write the material derivative $D_t=\partial_t+\bfv\cdot\nabla$ as $D_t=\partial_t+\bfv\partial_z+\bar{\bfv}\partial_{\bar z}$, and the main equations \eqref{main eq}-\eqref{Poisson eq} as\footnote{The advantage of using complex notations is evident from the simplicity of the basic identities in \S\ref{A1} and the fact that $2\partial_z\bfv=\text{div} \bfv+i\,\text{curl}\bfv$.}
\begin{align}\label{main-complex}
\begin{cases}
D_t \bar {\bfv}=-2\partial_z P-2\partial_z \phi  \quad&\mbox{in}\quad \Omega(t),  \\
\Re(\partial_z \bfv)=0\quad&\mbox{in}\quad \Omega(t), \\
P=0\quad &\textrm{on}\quad \partial\Omega(t),\\
2\partial_z\phi=\int_{\Omega(t)}\frac1{z-z'}\,dA(z').
\end{cases}
\end{align}
Applying $D_t$ to the first equation in \eqref{main-complex} and using identity \eqref{dtz} and the second equation in \eqref{main-complex} yields the quasilinear equation 
\begin{equation}\label{quasi}
D_t^2\barbfv -2\partial_\barz P\partial_z\barbfv+2\partial_z P\partial_\barz \barbfv=-2\partial_z D_tP-D_t(2\partial_z\phi).
\end{equation}
Applying $\partial_\barz$ to the first equation of \eqref{main-complex},  and using \eqref{dtz}, the second equation in \eqref{main-complex}  again, and taking real and imaginary parts gives
\begin{equation}\label{zzbarp}
-2\partial_z\partial_\barz P=2\partial_z \partial_\barz\phi +\partial_\barz\bfv\partial_z\barbfv -\partial_z\bfv\partial_\barz\barbfv,
\end{equation}
and 
\begin{equation}\label{vorticity conservation}
D_t(\partial_z\bfv)=0,
\end{equation} 
and applying \eqref{dtzzbar} to \eqref{zzbarp} and use equations \eqref{main-complex}-\eqref{Poisson eq} we obtain
\begin{equation}\label{zzbardtp}
\begin{aligned}
-&\partial_z\partial_\barz D_tP=D_t(\partial_z \partial_\barz\phi) +\Re(\partial_\barz D_t \bfv \partial_z\barbfv -\partial_z D_t \bfv \partial_\barz\barbfv)-2 \Re\partial_\barz(\partial_z\bar\bfv\partial_\barz P)\\
&=\Re(2(\partial_\barz D_t \bfv \partial_z\barbfv -\partial_z D_t \bfv \partial_\barz\barbfv)+2\partial_z\barbfv\partial_\barz ^2\phi -2 \partial_\barz\partial_z\bar\bfv\partial_\barz P)\\&=
D_t(\partial_\barz  \bfv \partial_z\barbfv -\partial_z  \bfv \partial_\barz\barbfv)+2\Re(\partial_z\barbfv\partial_\barz ^2\phi - \partial_\barz\partial_z\bar\bfv\partial_\barz P)
\\&=D_t(\partial_\barz  \bfv \partial_z\barbfv -\partial_z  \bfv \partial_\barz\barbfv)+\Re\big(2 \partial_\barz \partial_z(\barbfv\partial_\barz\phi)+\partial_z\partial_\barz \barbfv D_t\bfv\big),
\end{aligned}\qquad \text{in } \Omega(t).
\end{equation}

\subsection{The Sequence of Equations}\label{seq of eq} 

 Let
\begin{equation}\label{hier eq}
G_k=(D_t^2 -2\partial_\barz P\partial_z+2\partial_z P\partial_\barz)D_t^k\barbfv,
\end{equation}
so $$G_0=    -2\partial_z D_tP-D_t(2\partial_z\phi)  $$ and by \eqref{dtmain},
\begin{equation}\label{recur}
G_{k+1}=D_tG_k+(2\partial_\barz D_tP\partial_z-2\partial_z D_tP\partial_\barz )D_t^k\barbfv.
\end{equation}
 Consequently,
 $$
 \begin{aligned}
 G_{k+1}&=\sum_{j=0}^k D_t^{k-j}(G_{j+1}-D_tG_j)+D_t^{k+1}G_0\\&=
 2\sum_{j=0}^k D_t^{k-j}( \partial_\barz D_tP\partial_z D_t^j\barbfv-\partial_z D_tP\partial_\barz D_t^j\barbfv  )-2D_t^{k+1}(\partial_z D_tP)-2D^{k+2}_t(2\partial_z\phi),
 \end{aligned}
 $$
 where by \eqref{dtz}
 $$\begin{aligned}
 D_t^{k+1}(\partial_z D_tP)&=\partial_z D_t^{k+2}P+\sum_{j=0}^k D_t^{k-j}[D_t, \partial_z]D_t^{j+1}P\\&=
 \partial_z D_t^{k+2}P+\sum_{j=0}^k D_t^{k-j} (\partial_\barz\barbfv\partial_z  D_t^{j+1}P - \partial_z\barbfv \partial_\barz D_t^{j+1}P),
 \end{aligned}$$
 therefore
 \begin{equation}\label{gk}
 \begin{aligned}
 G_{k+1}&=2\sum_{j=0}^k D_t^{k-j}( \partial_{\bar z} D_tP\partial_z D_t^j\bar{\bf v}-\partial_z D_tP\partial_{\bar z} D_t^j\bar{\bf v} )-2\sum_{j=0}^k D_t^{k-j} (\partial_{\bar z}\bar{\bf v}\partial_z  D_t^{j+1}P - \partial_z\bar{\bf v} \partial_{\bar z} D_t^{j+1}P)
\\& -2\partial_z D_t^{k+2}P-2D^{k+2}_t(2\partial_z\phi),
 \end{aligned}
 \end{equation}
 where by \eqref{dtzzbar}, \eqref{zzbardtp},
\begin{equation}\label{dkp}
\begin{aligned}
\partial_z\partial_\barz D_t^{k+2}P&=\sum_{j=0}^k D_t^{k-j}[\partial_z\partial_\barz, D_t]D_t^{j+1}P+D_t^{k+1}\partial_z\partial_\barz D_tP\\&
=2\Re\sum_{j=0}^k D_t^{k-j}(\partial_\barz(\partial_z\barbfv\partial_\barz D_t^{j+1}P))+D_t^{k+1}\partial_z\partial_\barz D_tP\\&=-D_t^{k+2}(\partial_\barz  \bfv \partial_z\barbfv -\partial_z  \bfv \partial_\barz\barbfv)
\\&+2\Re\sum_{j=0}^k D_t^{k-j}(\partial_\barz(\partial_z\barbfv\partial_\barz D_t^{j+1}P))-\Re D_t^{k+1}
\big(2 \partial_\barz \partial_z(\barbfv\partial_\barz\phi)+\partial_z\partial_\barz \barbfv D_t\bfv\big).
\end{aligned}
\end{equation}

\subsection{The energy sequence}\label{energy sq}

We begin with the following basic energy identity for the quasilinear equations \eqref{quasi}-\eqref{hier eq}.
\begin{lemma}\label{energyid}  
Let $\Omega(t)$ be the domain convected by an incompressible velocity field $\bfv$ and $D_t$ be the material derivative. Let 
 $$D_t^2\Theta -2\partial_\barz P\partial_z\Theta+2\partial_z P\partial_\barz \Theta=G, $$
and $$E_\Theta(t)=\int_{\Omega(t)}\{|D_t\Theta|^2+2P(\partial_z\Theta\partial_\barz\bar\Theta-\partial_\barz\Theta\partial_z\bar\Theta) \}     \,dA(z).$$
 Assume $P\Re \{(\bfn\partial_z-\bar\bfn\partial_\barz)\Theta D_t\bar\Theta \}=0$\footnote{We state this more general assumption only in this Lemma for the sake of upcoming works where there is a flat bottom.}
   on $\partial\Omega(t)$.  
 Then
 \begin{equation}\label{energyide}\frac {d}{dt}E_\Theta(t)=2\int_{\Omega(t)} \{\Re D_t\bar\Theta G+ D_tP(\partial_z\Theta\partial_\barz\bar\Theta-\partial_\barz\Theta\partial_z\bar\Theta) \}     \,dA(z)
\end{equation}
\end{lemma}
\begin{proof}
Applying the incompressibility of the fluid: $\Re(\partial_z\bfv)=0$ and \eqref{dtzz} yields
$$\begin{aligned}
\frac {d}{dt}E_\Theta(t)&=\int_{\Omega(t)}D_t\{|D_t\Theta|^2+2P(\partial_z\Theta\partial_\barz\bar\Theta-\partial_\barz\Theta\partial_z\bar\Theta) \}     \,dA(z)\\&=
\int_{\Omega(t)} \{2\Re D_t\bar\Theta D_t^2\Theta+4P\Re (\partial_z\Theta\partial_\barz\bar {D_t\Theta}-\partial_\barz\Theta\partial_z\bar {D_t\Theta})
+2D_tP(\partial_z\Theta\partial_\barz\bar\Theta-\partial_\barz\Theta\partial_z\bar\Theta) \}     \,dA(z)
\end{aligned} 
$$
Integration by parts gives \eqref{energyide}.
\end{proof}

 Let 
$$E_{D_t^k\barbfv}(t)= \int_{\Omega(t)}\{|D_t^{k+1}\barbfv|^2+2P(\partial_zD_t^k\barbfv\partial_\barz D_t^k\bfv-\partial_\barz D_t^k\barbfv\partial_zD_t^k\bfv) \}     \,dA(z)$$ 
By Lemma~\ref{energyid}, 
\begin{equation}\label{dtek}
\frac {d}{dt}E_{D_t^k\barbfv} (t)=2\Re\int_{\Omega(t)} \{ {D_t^{k+1}\bfv} G_k+ D_tP(\partial_z{D_t^k\barbfv}\partial_\barz {D_t^k\bfv}-\partial_\barz{D_t^k\barbfv}\partial_z{D_t^k\bfv}) \}     \,dA(z).
\end{equation}
We compute further the following term on the right hand side of \eqref{dtek}: 
$$-4\Re \int_{\Omega(t) }D_t^{k+1}\bfv\partial_z D_t^{k+1}P\,dA(z).$$
Integration by parts yields
\begin{equation}\label{parte1}-4\Re \int_{\Omega(t) }D_t^{k+1}\bfv\partial_z D_t^{k+1}P\,dA(z)= 4\Re \int_{\Omega(t) }\partial_z D_t^{k+1}\bfv  D_t^{k+1}P\,dA(z),
\end{equation}
because $D_t^{k+1}P=0$ on $\partial\Omega(t)$. We compute, by \eqref{dtz} and \eqref{vorticity conservation}, that
\begin{equation}\label{parte2}
\partial_z D_t^{k+1}\bfv=\sum_{j=0}^k D_t^{k-j}[\partial_z, D_t]D_t^j\bfv+ D_t^{k+1}(\partial_z \bfv)=\sum_{j=0}^k D_t^{k-j}(-\partial_\barz\barbfv\partial_z D_t^j\bfv + \partial_z\barbfv \partial_\barz D_t^j\bfv).
\end{equation}
Substituting \eqref{gk}, \eqref{parte1}-\eqref{parte2} into \eqref{dtek} gives
 \begin{equation}\label{dtek1}
\begin{aligned}
\frac {d}{dt}E_{D_t^k\barbfv} (t)&=2\Re\int_{\Omega(t)} D_tP\,(\partial_z{D_t^k\barbfv}\partial_\barz {D_t^k\bfv}-\partial_\barz{D_t^k\barbfv}\partial_z{D_t^k\bfv})     \,dA(z)\\&
+4\Re\sum_{j=0}^k \int_{\Omega(t)}  D_t^{k+1}P \,D_t^{k-j}( \partial_z\barbfv \partial_\barz D_t^j\bfv-\partial_\barz\barbfv\partial_z D_t^j\bfv )  \,dA(z)\\&
+4 \Re \sum_{j=0}^{k-1}  \int_{\Omega(t)} \{ {D_t^{k+1}\bfv} D_t^{k-1-j}( \partial_\barz D_tP\partial_z D_t^j\barbfv-\partial_z D_tP\partial_\barz D_t^j\barbfv  )\} \,dA(z)\\&
+  4\Re\sum_{j=0}^{k-1} \int_{\Omega(t)} \{ {D_t^{k+1}\bfv} D_t^{k-1-j} (\partial_z\barbfv \partial_\barz D_t^{j+1}P-\partial_\barz\barbfv\partial_z  D_t^{j+1}P  )    \} \,dA(z)\\&-
4\Re\int_{\Omega(t)}  {D_t^{k+1}\bfv}\,   D^{k+1}_t(2\partial_z\phi)  \,dA(z).
\end{aligned}
\end{equation}
 \eqref{dtek1} holds for any solution of \eqref{main eq}-\eqref{Poisson eq}.\footnote{\eqref{dtek1} also holds if the fluid domain $\Omega(t)$ has a fixed flat bottom on which the velocity satisfies $\bfn\cdot\bfv=0$.}
 
 \subsection{The gravity terms}\label{gravity}
 We know $(\bfv_0, \Omega_0(t))=(0, \text{ the unit disk})$ is an equilibrium state of the free boundary problem \eqref{main eq}- \eqref{Poisson eq}. To analyze the energy evolution in \eqref{dtek1} for perturbations near the equilibrium state, we assume 
$ D_t^j\bfv$, $j\ge 0$ and their spatial derivatives, and $|z(\alpha, t)|^2-1$, where $z=z(\alpha,t)$ is the parametric equation of $\partial\Omega(t)$,  are small quantities of order 1.

We will focus on the gravity terms in \eqref{dtek1} and show in this section that  
\begin{itemize}
\item
1. $2\partial_z\phi-\pi \barz $ is a small holomorphic quantity of order 1 in $\Omega(t)$. 
\item
2. $\partial_z\phi$ is quadratic on $\partial\Omega(t)$ modulo  an anti-holomorphic term;
\item
3. $\Re\int_{\Omega(t)}  {D_t^{k+1}\bfv}\,   D^{k+1}_t(2\partial_z\phi)  \,dA(z)$ is quintic modulo $\frac d{dt}(\text{some correcting functional})$, provided the vorticity $2\Im(\partial_z\bfv)=0$.
\item
4. $ D_t(2\partial_z\phi)$ is quadratic on $\partial\Omega$ provided $2\Im(\partial_z\bfv)=0$, and
\begin{equation}\label{laplace-dtphi}
\Delta D_t(2\partial_z\phi)=4\partial_z(\partial_\barz\bfv\partial_z^2\phi)+2\pi\partial_z\partial_\barz\barbfv\qquad\text{on }\Omega(t)
\end{equation}
\end{itemize}
We will work with  general vorticity in our calculations, as the formulas may be useful in understanding the role of vorticity in fluid motion.

We begin with $\partial_z\phi$. Let $\partial\Omega(t)$ be given by $z=z(\alpha, t)$ counter-clockwise, so the outward unit normal to $\partial\Omega(t)$ is $\bf n=\frac {-iz_\alpha}{|z_\alpha|}$.  We have, by Stokes' Theorem, 
$$\begin{aligned}
2\partial_z\phi&=\int_{\Omega(t)}\frac1{z-z'}\,dA(z')\\&=-2\int_{\Omega(t)}\partial_{z'}\ln|z-z'|\,dA(z')\\&=-
i\int\bar z_\alpha\ln|z-z(\alpha,t)|\,d\alpha.
\end{aligned}
$$
Integration by parts yields, for $z\in\Omega(t)$, 
$$\begin{aligned}
2\partial_z\phi&=-i\int \ln|z-z(\alpha,t)| \,d \overline {(z(\alpha,t)-z)}\\&=
\frac i2\int \frac { {\barz(\alpha,t)-\barz}}{z(\alpha,t)-z}z_\alpha\,d\alpha=\pi \bar z-\frac1{2i}\int \frac { {\bar z(\alpha,t)}}{z(\alpha,t)-z}z_\alpha\,d\alpha.
\end{aligned}
$$
 Now  assume $|z(\alpha,t)|^2-1$ is so small  that $0\in\Omega(t)$.   We can rewrite by Cauchy integral formula that
 \begin{equation}\label{gravity1}
2\partial_z\phi-\pi \bar z=-\frac1{2i}\int \frac {  z_\alpha(\alpha,t)}{z(\alpha,t)-z}\big(\barz(\alpha,t)-\frac1{z(\alpha,t)}\big)\,d\alpha.
\end{equation}
This proves  assertion 1. We continue to rewrite
$$\begin{aligned}
2\partial_z\phi-\pi \bar z&=-\frac1{2i}\int \frac {  z_\alpha(\alpha,t)}{z(\alpha,t)-z}\big(\barz(\alpha,t)-\frac1{z(\alpha,t)}\big)\,d\alpha\\&
=-\frac1{2i}\int \big (\frac {  1}{z(\alpha,t)-z}+\frac{\barz\barz(\alpha,t)}{\barz(\alpha,t)-\barz}\big)\big(\barz(\alpha,t)-\frac1{z(\alpha,t)}\big)z_\alpha\,d\alpha\\&+\frac1{2i}\int \big (\frac{\barz\barz(\alpha,t)}{\barz(\alpha,t)-\barz}\big)\big(\barz(\alpha,t)-\frac1{z(\alpha,t)}\big)z_\alpha\,d\alpha,
\end{aligned}
$$
the first term on the right hand side  is quadratic on $\partial\Omega(t)$
and the second term is anti-holomorphic, this proves  assertion 2  above.

We consider next $\Re\int_{\Omega(t)}  {D_t^{k+1}\bfv}\,   D^{k+1}_t(2\partial_z\phi)  \,dA(z)$ for $k=0$.
Taking material derivative $D_t$ to $2\partial_z\phi$ yields
\begin{equation}\label{dtdphi}
2D_t(\partial_z\phi)=\int_{\Omega(t)}\frac{-\bfv+\bfv(z',t)}{(z-z')^2}\,dA(z'),\end{equation}
so by symmetry,
$$\begin{aligned}
8&\int_{\Omega(t)}  {D_t\bfv}\,   D_t(2\partial_z\phi)  \,dA(z)=4\int_{\Omega}\int_{\Omega}\frac{-\bfv(z)+\bfv(z')}{(z-z')^2}D_t\bfv(z)\,dA(z')\,dA(z)\\&
=-2\int_{\Omega}\int_{\Omega}\frac{(\bfv(z)-\bfv(z'))(D_t\bfv(z)-D_t\bfv(z'))}{(z-z')^2}\,dA(z')\,dA(z)\\&
=-\frac d{dt}\int_{\Omega(t)}\int_{\Omega(t)}\frac{(\bfv(z,t)-\bfv(z',t))^2}{(z-z')^2}\,dA(z')\,dA(z)\\&-2
\int_{\Omega(t)}\int_{\Omega(t)}\frac{(\bfv(z,t)-\bfv(z',t))^3}{(z-z')^3}\,dA(z')\,dA(z).
\end{aligned}
$$
We compute $\Re\int_{\Omega(t)}  {D_t^{k+1}\bfv}\,   D^{k+1}_t(2\partial_z\phi)  \,dA(z)$ for $k\in\mathbb N$  similarly:
\begin{equation}\label{dtvphi}
\begin{aligned}
8&\int_{\Omega(t)}  {D_t^{k+1}\bfv}\,   D_t^{k+1}(2\partial_z\phi)  \,dA(z)=4\int_{\Omega}D_t^{k+1}\bfv(z)\,dA(z)D_t^{k}\big(\int_{\Omega}\frac{-\bfv(z)+\bfv(z')}{(z-z')^2}\,dA(z')\big)\\&
=-2\int_{\Omega}\int_{\Omega}\frac{(D_t^{k+1}\bfv(z)-D_t^{k+1}\bfv(z'))(D_t^k\bfv(z)-D_t^k\bfv(z'))}{(z-z')^2}\,dA(z')\,dA(z)+R\\&
=-\frac d{dt}\int_{\Omega(t)}\int_{\Omega(t)}\frac{(D_t^k\bfv(z,t)-D_t^k\bfv(z',t))^2}{(z-z')^2}\,dA(z')\,dA(z)\\&-2
\int_{\Omega(t)}\int_{\Omega(t)}\frac{(D_t^k\bfv(z,t)-D_t^k\bfv(z',t))^2(\bfv(z,t)-\bfv(z',t))}{(z-z')^3}\,dA(z')\,dA(z)+R,
\end{aligned}
\end{equation}
where
$$
\begin{aligned}
R&=2\int_{\Omega}(D_t^{k+1}(\bfv(z)-D_t^{k+1}\bfv(z'))\,dA(z)D_t^{k}\big(\int_{\Omega}\frac{-\bfv(z)+\bfv(z')}{(z-z')^2}\,dA(z')\big)\\&+2\int_{\Omega}\int_{\Omega}\frac{(D_t^{k+1}\bfv(z)-D_t^{k+1}\bfv(z'))(D_t^k\bfv(z)-D_t^k\bfv(z'))}{(z-z')^2}\,dA(z')\,dA(z),
\end{aligned}
$$
which is a linear combination  of terms of the following types:
\begin{equation}\label{r-type2}
\int_{\Omega}\int_{\Omega}\frac{\Pi_{l=0}^m(D_t^{j_l}\bfv(z)-D_t^{j_l}\bfv(z'))}{(z-z')^{m+1}}\,dA(z')\,dA(z),
\end{equation}
where $j_0=k+1$, $j_1+\dots+j_m=k+1-m$, $j_l\ge 0$, and $m\ge 2$.
Observe that $\partial_z D_t^j \bfv(z)$, $j\ge 1$,  is quadratic, because of \eqref{vorticity conservation}. It follows from the following lemma that  the terms on the last line of \eqref{dtvphi} are quintic provided the vorticity $2\Im\partial_z\bfv=0$.\footnote{The Lemma applies to the case where $m=2$. Clearly the same method also applies to the case where $m=3$.}

\begin{lemma}\label{lemma1.2} Let $\partial\Omega$ be given by $z=z(\alpha)$ counter-clockwise.  Assume $f$, $g$, $h$ are of order 1, and $\partial_z f(z)$, $\partial_z g(z)$, $\partial_z h(z)$ are quadratic. Then 
\begin{equation}\label{r-type}
\int_{\Omega}\int_{\Omega}\frac{(f(z)-f(z'))(g(z)-g(z'))(h(z)-h(z'))}{(z-z')^3}\,dA(z')\,dA(z),
\end{equation}
is quintic, provided  $\sup_{\alpha}\big||z(\alpha)|^2-1\big|\le\epsilon <\frac12$, and $|z(\cdot)|^2-1$ and $\epsilon$ are small quantities of order 1. 
\end{lemma}

\begin{proof}
We have 
\begin{equation}\label{r-type1}
\begin{aligned}
-2&\int_{\Omega}\int_{\Omega}\frac{(f(z)-f(z'))(g(z)-g(z'))(h(z)-h(z'))}{(z-z')^3}\,dA(z')\,dA(z),
\\&=\int_{\Omega}\int_{\Omega}\partial_z\partial_{z'}\big(\frac{(f(z)-f(z'))(g(z)-g(z'))(h(z)-h(z'))}{(z-z')}\big)\,dA(z')\,dA(z)\\& 
+2\int_{\Omega}\int_{\Omega}\partial_z\big(\frac{\partial_{z'}f(z')(g(z)-g(z'))(h(z)-h(z'))}{(z-z')}\big)\,dA(z')\,dA(z)\\& 
+2\int_{\Omega}\int_{\Omega}\partial_z\big(\frac{\partial_{z'}g(z')(f(z)-f(z'))(h(z)-h(z'))}{(z-z')}\big)\,dA(z')\,dA(z)
\\& 
+2\int_{\Omega}\int_{\Omega}\partial_z\big(\frac{\partial_{z'}h(z')(g(z)-g(z'))(f(z)-f(z'))}{(z-z')}\big)\,dA(z')\,dA(z)
\\&+\int_{\Omega}\int_{\Omega}\frac{\partial_z\partial_{z'}\big((f(z)-f(z'))(g(z)-g(z'))(h(z)-h(z'))\big)}{(z-z')}\,dA(z')\,dA(z)
\end{aligned}
\end{equation}
It is clear by the assumption that the last term above is quintic. We handle the remaining terms by Stokes' Theorem. 

We write, by Stokes' Theorem, 
$$\begin{aligned}
 I_2:=2&\int_{\Omega}\int_{\Omega}\partial_z\big(\frac{\partial_{z'}f(z')(g(z)-g(z'))(h(z)-h(z'))}{(z-z')}\big)\,dA(z')\,dA(z)\\&=i\int_{\Omega}\int \frac{\barz_\alpha(\alpha)\partial_{z'}f(z')(g(z(\alpha))-g(z'))(h(z(\alpha))-h(z'))}{(z(\alpha)-z')}\,dA(z')\,d\alpha, 
\end{aligned}
$$
Observe $$\frac 1{z(\alpha)-z'}-\frac{\barz_1(\alpha)}{1-z'\barz_1(\alpha)}=\frac {1-z(\alpha)\barz_1(\alpha)}{(z(\alpha)-z')(1-z'\barz_1(\alpha))},$$
 where $\barz_1(\alpha)=(1-\epsilon)\barz(\alpha)$.
 We rewrite $I_2$ further as
$$\begin{aligned}
I_2&=i\int_{\Omega}\int \barz_\alpha(\alpha)\partial_{z'}f(z')(g(z(\alpha))-g(z'))(h(z(\alpha))-h(z'))\frac 
{1-z(\alpha)\barz_1(\alpha)}{(z(\alpha)-z')(1-z'\barz_1(\alpha))}
\,dA(z')\,d\alpha, \\&
+i\int_{\Omega}\int \frac{\barz_\alpha(\alpha)\barz_1(\alpha)\partial_{z'}f(z')(g(z(\alpha))-g(z'))(h(z(\alpha))-h(z'))}{1-
z'\barz_1(\alpha)}\,dA(z')\,d\alpha=:I_{21}+I_{22}
\end{aligned}
$$
It is clear that $I_{21}$ is quintic. We apply Stokes' Theorem on $I_{22}$ to yield
$$
\begin{aligned}
I_{22}=2(1-\epsilon)&\int_{\Omega}\int_{\Omega}\frac{\barz\partial_{z'}f(z')\partial_z\big((g(z)-g(z'))(h(z)-h(z'))\big)}{\big(1-(1-\epsilon)z'\barz\big)}\,dA(z')\,dA(z)
\end{aligned}
$$
which implies that $I_{22}$ is also quintic. 

By Stokes' Theorem 
we write
$$\begin{aligned}
I_1:=&\int_{\Omega}\int_{\Omega}\partial_z\partial_{z'}\big(\frac{(f(z)-f(z'))(g(z)-g(z'))(h(z)-h(z'))}{(z-z')}\big)\,dA(z')\,dA(z)\\&=-\frac14\int\int \frac{\barz_\alpha(\alpha)\barz_{\alpha'}(\alpha')(f(z(\alpha))-f(z(\alpha')))(g(z(\alpha))-g(z(\alpha'))(h(z(\alpha))-h(z(\alpha'))}{(z(\alpha)-z(\alpha'))}\,d\alpha\,d\alpha'
\end{aligned}
$$
Because  $|z(\alpha)|^2-1$ is small, we rewrite
$$\begin{aligned}
I_1&= -\frac14\int\int {\barz_\alpha\barz_{\alpha'}(f(z)-f(z'))(g(z)-g(z')(h(z)-h(z'))}\big(\frac1{z-z'}-\frac{\barz\barz'}{\barz'-\barz}\big)\,d\alpha\,d\alpha'\\&-
\frac14\int\int {\barz_\alpha\barz_{\alpha'}(f(z)-f(z'))(g(z)-g(z')(h(z)-h(z'))}\big(\frac{\barz\barz'}{\barz'-\barz}\big)\,d\alpha\,d\alpha'=:I_{11}+I_{12}
\end{aligned}
$$
We apply Stokes' Theorem to $I_{12}$  to yield
$$\begin{aligned}
I_{12}=\int_{\Omega}\int_{\Omega}\frac{\barz'\barz\partial_z\partial_{z'}\big((f(z)-f(z'))(g(z)-g(z'))(h(z)-h(z'))\big)}{(\barz'-\barz)}\,dA(z')\,dA(z)
\end{aligned}
$$
therefore $I_{12}$  is quintic. Now we handle $I_{11}$. Observe 
$$\frac1{z-z'}-\frac{\barz\barz'}{\barz'-\barz}=\frac{\barz'(1-|z|^2)-\barz(1-|z'|^2) }{|z-z'|^2},$$
and
$$\frac{\barz'(1-|z|^2)}{|z-z'|^2} =-\frac{(1-\epsilon)\barz'^2(1-|z|^2)}{(\barz-\barz')(1-(1-\epsilon)z \barz')}
+\frac{\barz'(1-|z|^2)(1-(1-\epsilon)|z'|^2)}{|z-z'|^2(1-(1-\epsilon)z \barz')}.$$
We split $I_{11}$ into 4 terms: the first  is 
$$I_{111}:=\frac14\int\int {\barz_\alpha\barz_{\alpha'}(f(z)-f(z'))(g(z)-g(z')(h(z)-h(z'))}\big(  
\frac{(1-\epsilon)\barz'^2(1-|z|^2)}{(\barz-\barz')(1-(1-\epsilon)z \barz')}
\big)\,d\alpha\,d\alpha'.$$
Applying Stokes's Theorem to $I_{111}$ yields 
$$I_{111}= -\frac i2\int\int_{\Omega} {\barz_\alpha\partial_{z'}((f(z)-f(z'))(g(z)-g(z')(h(z)-h(z')))}\big(  
\frac{(1-\epsilon)\barz'^2(1-|z|^2)}{(\barz-\barz')(1-(1-\epsilon)z \barz')}
\big)\,d\alpha\,dA(z')
$$
from here it is clear this term is quintic. The second term is the symmetric counterpart of $I_{111}$ so is also quintic, and it is clear the remaining two terms are quintic. This proves $I_{11}$ is quintic and concludes the proof of the Lemma. 
\end{proof}

\begin{remark} Similar to Lemma~\ref{lemma1.2}, we can show 
\begin{equation}
\int_{\Omega}\int_{\Omega}\frac{(f(z)-f(z'))(g(z)-g(z'))}{(z-z')^2}\,dA(z')\,dA(z),
\end{equation}
is quartic, provided  $f$, $g$ are of order 1,  $\partial_z f(z)$, $\partial_z g(z)$  are quadratic, and $\partial\Omega$ is a small perturbation of the unit disk.
This finishes the proof of assertion 3 above. 
\end{remark}
Assume the vorticity $2\partial_z\bfv=0$. Applying Stokes Theorem and then the Cauchy integral formula to \eqref{dtdphi}, we get 
$$\begin{aligned}2&D_t(\partial_z\phi)=\frac i2\int_{\partial\Omega(t)}\frac{(-\bfv+\bfv(z',t))\barz_\alpha'}{z-z(\alpha',t)}\,d\alpha'\\&
=\frac i2\int_{\partial\Omega(t)}\big(\frac{1}{z-z(\alpha',t)}-\frac{\barz\barz(\alpha',t)}{\barz(\alpha',t)-\barz}\big)(-\bfv+\bfv(z',t))\barz_\alpha'\,d\alpha'
\end{aligned}$$
This shows $D_t(\partial_z\phi)$ is quadratic on $\partial\Omega$ and the assertion 4.
\subsection{A discussion on equation \eqref{dtek1} and the systematic  procedure to find further cancellations in the quartic terms}

Assume in addition that the vorticity of the fluid is zero: $\Im(2\partial_z\bfv)=0$, then $P>0$ in $\Omega(t)$, c.f.\cite{wu1,wu2},  and the quadratic part of the energy functional $E_{D_t^k\barbfv} (t)$  is positive definite (this is because $\partial_zD_t^k\bfv=[\partial_z, D_t^k]\bfv$ is quadratic, so  $\partial_\barz D_t^k\barbfv\partial_zD_t^k\bfv$ is quartic);
using the results in \S\ref{gravity} on the gravity $-2\partial_\barz\phi$, we have that the right hand side of \eqref{dtek1} is quartic around the circular equilibrium; so the quadratic nonlinearities in the quasilinear equation \eqref{quasi}, in the case of zero vorticity, is already absent from the energy evolution in \eqref{dtek1}.\footnote{The same conclusion holds  for the two dimensional water waves, where the gravity is a constant.} 

The evolutionary equations in  \eqref{dtek1} with general vorticity may be useful for the study of the effects of the vorticity on the long-time behavior of the solutions. We will explore this in upcoming works.

We now proceed to find further cancellations on the right-hand side of \eqref{dtek1} to deduce the quartic integrability of the irrotational incompressible self-gravitating fluid free boundary problem near the circular equilibrium. We will work with general vorticity however, as the more general evolutionary equations of the energy functionals may be useful for the study of the effects of the vorticity. 

Observe that after repeatedly applying  \eqref{dtzz},  integration by parts, and  the following variations of \eqref{dtzz}:
$$\begin{aligned}-\partial_\barz g\partial_z D_t f+ \partial_z g \partial_\barz D_t f&=D_t(-\partial_\barz g\partial_z f+ \partial_z g \partial_\barz f)+ (\partial_\barz D_tg\partial_z f- \partial_z D_tg \partial_\barz f)\\
2\Re( -\partial_\barz \bar f\partial_z D_t f+ \partial_z \bar f \partial_\barz D_t f)&=D_t(-\partial_\barz \bar f\partial_z f+ \partial_z \bar f \partial_\barz f)
\end{aligned}$$
 the right hand side of \eqref{dtek1}, except for the gravity term, can be written as a linear combination of terms of the following form:
\begin{equation}\label{energyquartic}
\Re\int_{\Omega(t)} D_t^{l+1}P\,D_t^{n}(\partial_z{D_t^{m}\barbfv}\partial_\barz {D_t^m\bfv}-\partial_\barz{D_t^m\barbfv}\partial_z{D_t^m\bfv})     \,dA(z),
\end{equation}
where $0\le l,\, m\le k$,  $0\le n\le k+1-m$, $l+n+2m= 2k$.
 That is,
\begin{equation}\label{dtek2}
\begin{aligned}
\frac {d}{dt}E_{D_t^k\barbfv} (t)&=\sum_{\substack{0\le l,\, m\le k \\ 0\le n\le k+1-m\\ l+n+2m= 2k}}c_{l,m,n} \Re\int_{\Omega(t)} D_t^{l+1}P\,D_t^{n}(\partial_z{D_t^{m}\barbfv}\partial_\barz {D_t^m\bfv}-\partial_\barz{D_t^m\barbfv}\partial_z{D_t^m\bfv})     \,dA(z),
\\&-
4\Re\int_{\Omega(t)}  {D_t^{k+1}\bfv}\,   D^{k+1}_t(2\partial_z\phi)  \,dA(z)
\end{aligned}
\end{equation}
for some $c_{l,m,k}\in \mathbb Z$.
In what follows we explain how to use  Lemma \ref{gdtchange} to rewrite the  term \eqref{energyquartic}  in  the form $\frac d{dt} \text{(quartic correcting terms)+quintic terms+vorticity \& gravity terms}$, and proving the following  energy identity 
\begin{equation}\label{menergy1}
\frac {d}{dt}\big(E_{D_t^k\barbfv} (t)-\text{some quartic correcting terms\big)= quintic terms+vorticity \& gravity terms};
\end{equation}  
here the "vorticity \& gravity terms"   are quintic by the results in \S\ref{gravity}, if the vorticity $2\Im(\partial_z\bfv)=0$. The method of constructing the correcting energy functionals  is inspired by the work  \cite{wu5}.

Let $\Delta^{-1}$ be defined by 
$$\Delta (\Delta^{-1} f)=f\quad \text{in }\Omega;\qquad \Delta^{-1} f=0\quad\text{on }\partial\Omega.$$
Using 
\eqref{dkp} and the Green's identity, we rewrite the  term \eqref{energyquartic}  as

\begin{equation}\label{energyquartic1}
\begin{aligned}
&\Re\int_{\Omega(t)} D_t^{l+1}P\,D_t^{n}(\partial_z{D_t^{m}\barbfv}\partial_\barz {D_t^m\bfv}-\partial_\barz{D_t^m\barbfv}\partial_z{D_t^m\bfv})     \,dA(z)\\=
&\int_{\Omega(t)} \Delta D_t^{l+1}P\Delta^{-1} \,D_t^{n}(\partial_z {D_t^{m}\barbfv}\partial_\barz {D_t^m\bfv}-\partial_\barz{D_t^m\barbfv}\partial_z{D_t^m\bfv}) \,dA(z)   \\&=
-4I_1+I_2,
\end{aligned}
\end{equation}
where
$$I_1= \int_{\Omega(t)}
 D_t^{l+1}(\partial_\barz  \bfv \partial_z\barbfv -\partial_z  \bfv \partial_\barz\barbfv)\Delta^{-1} \,D_t^{n}(\partial_z{D_t^{m}\barbfv}\partial_\barz {D_t^m\bfv}-\partial_\barz{D_t^m\barbfv}\partial_z{D_t^m\bfv}) \,dA(z), 
$$
and
\begin{equation}\label{vor-gra}
\begin{aligned}
I_2&=
8\Re \sum_{j=1}^{l} \int_{\Omega(t)}
 D_t^{l-j}(\partial_\barz(\partial_z\barbfv\partial_\barz D_t^{j}P))
 \Delta^{-1} \,D_t^{n}(\partial_z{D_t^{m}\barbfv}\partial_\barz {D_t^m\bfv}-\partial_\barz{D_t^m\barbfv}\partial_z{D_t^m\bfv}) \,dA    \\&
 -  4\Re \int_{\Omega(t)}
 D_t^{l}
 \big(2 \partial_\barz \partial_z(\barbfv\partial_\barz\phi)+\partial_z\partial_\barz \barbfv D_t\bfv\big)
 \Delta^{-1} \,D_t^{n}(\partial_z{D_t^{m}\barbfv}\partial_\barz {D_t^m\bfv}-\partial_\barz {D_t^m\barbfv}\partial_z{D_t^m\bfv}) \,dA    .
 \end{aligned}
\end{equation}
Observe that $I_2$ is quintic if the vorticity $2\Im(\partial_z\bfv)=0$, by the results in \S\ref{gravity} and \eqref{laplace-boundary}.  Next we rewrite the term $I_1$ as a sum:
\begin{equation}\label{energyquartic2}
\begin{aligned}
&  I_1:=\int_{\Omega(t)}
 D_t^{l+1}(\partial_\barz  \bfv \partial_z\barbfv -\partial_z  \bfv \partial_\barz\barbfv)\Delta^{-1} \,D_t^{n}(\partial_z{D_t^{m}\barbfv}\partial_\barz {D_t^m\bfv}-\partial_\barz{D_t^m\barbfv}\partial_z{D_t^m\bfv}) \,dA    \\&=
  \sum_{s=0}^{m-1}(-1)^{s}
 \int_{\Omega(t)} \big\{D_t^{l+1}(\partial_\barz D_t^s \bfv \partial_z\barbfv -\partial_z  D_t^s\bfv \partial_\barz\barbfv)\Delta^{-1} \,D_t^{n}(\partial_z{D_t^{m-s}\barbfv}\partial_\barz {D_t^m\bfv}-\partial_\barz{D_t^{m-s}\barbfv}\partial_z{D_t^m\bfv}) \\&+
   D_t^{l+1}(\partial_\barz D_t^{s+1} \bfv \partial_z\barbfv -\partial_z  D_t^{s+1}\bfv \partial_\barz\barbfv)\Delta^{-1} \,D_t^{n}(\partial_z{D_t^{m-s-1}\barbfv}\partial_\barz {D_t^m\bfv}-\partial_\barz{D_t^{m-s-1}\barbfv}\partial_z{D_t^m\bfv})\big\} \,dA    \\&+
    (-1)^{m}\int_{\Omega(t)}
 D_t^{l+1}(\partial_\barz D_t^m  \bfv \partial_z\barbfv -\partial_z  D_t^m\bfv \partial_\barz\barbfv)\Delta^{-1} \,D_t^{n}(\partial_z{\barbfv}\partial_\barz D_t^m{\bfv}-\partial_\barz{\barbfv}\partial_z{D_t^m\bfv}) \,dA,
\end{aligned}
\end{equation}
by Lemma \ref{gdtchange},  the symmetry of the last term and the fact that $l+n=2k-2m$ is even,  $I_1$ can be further  written as 
\begin{equation}\label{}
I_1=\frac12\frac d{dt} M_1+R_1
\end{equation}
where 
\begin{equation}\label{m1}
\begin{aligned}
&M_1=\\&\sum_{s=0}^{m-1}(-1)^{s}\int_{\Omega(t)}\big\{D_t^n(\partial_\barz D_t^m\bfv \partial_z D_t^{m-s-1}\barbfv-\partial_z D_t^m\bfv \partial_\barz  D_t^{m-s-1}\barbfv)\Delta^{-1} D_t^{l+1}(\partial_\barz D_t^s\bfv \partial_z \barbfv-\partial_z D_t^s\bfv \partial_\barz \barbfv)\\&+
D_t^n(\partial_\barz D_t^m\bfv \partial_zD_t^{m-s}\barbfv-\partial_z D_t^m\bfv \partial_\barz D_t^{m-s}\barbfv-\partial_\barz D_t^{m+1}\bfv\partial_z D_t^{m-s-1}\barbfv+\partial_zD_t^{m+1}\bfv \partial_\barz  D_t^{m-s-1}\barbfv)\\&\qquad\qquad\qquad\cdot\Delta^{-1} D_t^l(\partial_\barz D_t^{s}\bfv \partial_z \barbfv-\partial_z D_t^s\bfv \partial_\barz \barbfv)
\big\}\,dA
  \\&+2\sum_{s=1}^{k-m-l}(-1)^{m+s}\int_{\Omega(t)}D_t^{l+s}(\partial_\barz D_t^m  \bfv \partial_z\barbfv -\partial_z  D_t^m\bfv \partial_\barz\barbfv)\Delta^{-1} \,D_t^{n-s}(\partial_z{\barbfv}\partial_\barz D_t^m{\bfv}-\partial_\barz{\barbfv}\partial_z{D_t^m\bfv}) \,dA,\\&+
    (-1)^{k-l}\int_{\Omega(t)}
 D_t^{k-m}(\partial_\barz D_t^m  \bfv \partial_z\barbfv -\partial_z  D_t^m\bfv \partial_\barz\barbfv)\Delta^{-1} \,D_t^{k-m}(\partial_z{\barbfv}\partial_\barz D_t^m{\bfv}-\partial_\barz{\barbfv}\partial_z{D_t^m\bfv}) \,dA,
\end{aligned}
\end{equation}
here in \eqref{m1} we assumed $l\le n$. The case $l>n$ can be written down similarly. The remainder $R_1$ can be written straightforwardly using Lemma \ref{gdtchange}, we will not do so due to its length. Rather we will in the following section explicitly carry out the above procedure for $k=0, 1$  and write the precise quintic energy equalities. 
 We know $R_1$ is quintic when the vorticity 
$2\Im(\partial_z\bfv)=0$, by the results in \S\ref{gravity} and \eqref{laplace-boundary}, for all $k\ge 0$. This shows that when the vorticity $2\Im(\partial_z\bfv)=0$, there are appropriate quartic correction terms, so that 
$$
\frac {d}{dt}\big(E_{D_t^k\barbfv} (t)-\text{some quartic correcting terms}\big)= \text{quintic terms.}
$$ 
So the 2d incompressible irrotational self-gravitating fluid free boundary problem is quartic integrable. 

\subsection{The  Quintic energy equalities}\label{quintic eq}

We consider the first two energy functionals. By \eqref{dtek1},
\begin{equation}\label{dtek10}
\begin{aligned}
\frac {d}{dt}E_{\barbfv} (t)&=6\Re\int_{\Omega(t)} D_tP\,(\partial_z{\barbfv}\partial_\barz {\bfv}-\partial_\barz{\barbfv}\partial_z{\bfv})     \,dA(z)\\&-
4\Re\int_{\Omega(t)}  {D_t\bfv}\,   D_t(2\partial_z\phi)  \,dA(z).
\end{aligned}
\end{equation}
Using \eqref{energyquartic1}-\eqref{vor-gra}, Lemma~\ref{dtchange} we can write the first term on the right as

\begin{equation}
\begin{aligned}
&\Re\int_{\Omega(t)} D_tP\,(\partial_z{\barbfv}\partial_\barz {\bfv}-\partial_\barz{\barbfv}\partial_z{\bfv} )   \,dA(z)\\&=
-  4 \int_{\Omega(t)}
 D_t(\partial_\barz  \bfv \partial_z\barbfv -\partial_z  \bfv \partial_\barz\barbfv)\Delta^{-1} \,(\partial_z {\barbfv}\partial_\barz {\bfv}-\partial_\barz{\barbfv}\partial_z{\bfv}) \,dA    
\\&-  8\Re \int_{\Omega(t)}
 (\partial_z\barbfv\partial_\barz ^2\phi - \partial_\barz\partial_z\bar\bfv\partial_\barz P)
 \Delta^{-1} \,(\partial_z{\barbfv}\partial_\barz {\bfv}-\partial_\barz{\barbfv}\partial_z{\bfv}) \,dA  \\&=-2\frac d{dt}\int_{\Omega(t)}
 (\partial_\barz  \bfv \partial_z\barbfv -\partial_z  \bfv \partial_\barz\barbfv)\Delta^{-1} \,(\partial_z {\barbfv}\partial_\barz {\bfv}-\partial_\barz{\barbfv}\partial_z{\bfv}) \,dA  \\&+
 2\int_{\Omega(t)}
 (\partial_\barz  \bfv \partial_z\barbfv -\partial_z  \bfv \partial_\barz\barbfv)\mathcal [D_t,\Delta^{-1}] \,(\partial_z{\barbfv}\partial_\barz{\bfv}-\partial_\barz{\barbfv}\partial_z{\bfv}) \,dA  \\&-  4\Re \int_{\Omega(t)}
 \big(2 \partial_\barz \partial_z(\barbfv\partial_\barz\phi)+\partial_z\partial_\barz \barbfv D_t\bfv\big)
 \Delta^{-1} \,(\partial_z{\barbfv}\partial_\barz {\bfv}-\partial_\barz{\barbfv}\partial_z{\bfv}) \,dA;   
\end{aligned}
\end{equation}
furthermore, by the computations in \S\ref{gravity},
$$\begin{aligned}
4&\int_{\Omega(t)}  {D_t\bfv}\,   D_t(2\partial_z\phi)  \,dA(z)
=-\frac12\frac d{dt}\int_{\Omega(t)}\int_{\Omega(t)}\frac{(\bfv(z,t)-\bfv(z',t))^2}{(z-z')^2}\,dA(z')\,dA(z)\\&-
\int_{\Omega(t)}\int_{\Omega(t)}\frac{(\bfv(z,t)-\bfv(z',t))^3}{(z-z')^3}\,dA(z')\,dA(z).
\end{aligned}
$$
so
\begin{equation}\label{quintic0}
\begin{aligned}
&\frac {d}{dt}\big(E_{\barbfv} (t)+12\int_{\Omega(t)}
 (\partial_\barz  \bfv \partial_z\barbfv -\partial_z  \bfv \partial_\barz\barbfv)\Delta^{-1} \,(\partial_z{\barbfv}\partial_\barz {\bfv}-\partial_\barz{\barbfv}\partial_z{\bfv}) \,dA \\& -\frac12\Re\int_{\Omega(t)}\int_{\Omega(t)}\frac{(\bfv(z,t)-\bfv(z',t))^2}{(z-z')^2}\,dA(z')\,dA(z)\big    )\\ &=
 12\int_{\Omega(t)}
 (\partial_\barz  \bfv \partial_z\barbfv -\partial_z  \bfv \partial_\barz\barbfv)\mathcal [D_t,\Delta^{-1}] \,(\partial_z {\barbfv}\partial_\barz {\bfv}-\partial_\barz{\barbfv}\partial_z{\bfv}) \,dA   \\&-  24\Re \int_{\Omega(t)}
 \big(2 \partial_\barz \partial_z(\barbfv\partial_\barz\phi)+\partial_z\partial_\barz \barbfv D_t\bfv\big)
 \Delta^{-1} \,(\partial_z{\barbfv}\partial_\barz {\bfv}-\partial_\barz{\barbfv}\partial_z{\bfv}) \,dA  
 \\&+\Re\int_{\Omega(t)}\int_{\Omega(t)}\frac{(\bfv(z,t)-\bfv(z',t))^3}{(z-z')^3}\,dA(z')\,dA(z).
 \end{aligned}
\end{equation}
It is clear that by the results in \S\ref{gravity} and \eqref{laplace-boundary}, when the vorticity $2\Im(\partial_z\bfv)=0$, the right hand side of \eqref{quintic0} is quintic. 

Now by \eqref{dtek1}, 
 \begin{equation}\label{dtek11}
\begin{aligned}
\frac {d}{dt}E_{D_t\barbfv} (t)&=2\Re\int_{\Omega(t)} D_tP\,(\partial_z{D_t\barbfv}\partial_\barz {D_t\bfv}-\partial_\barz{D_t\barbfv}\partial_z{D_t\bfv})     \,dA(z)\\&
+4\Re \int_{\Omega(t)}  D_t^{2}P \,D_t( \partial_z\barbfv \partial_\barz \bfv-\partial_\barz\barbfv\partial_z \bfv )  \,dA(z)\\&
+4\Re \int_{\Omega(t)}  D_t^{2}P \,( \partial_z\barbfv \partial_\barz D_t\bfv-\partial_\barz\barbfv\partial_z D_t\bfv )  \,dA(z)
\\&
+8 \Re  \int_{\Omega(t)} \{ {D_t^{2}\bfv} ( \partial_\barz D_tP\partial_z \barbfv-\partial_z D_tP\partial_\barz \barbfv  )\} \,dA(z)\\&
-
4\Re\int_{\Omega(t)}  {D_t^{2}\bfv}\,   D^{2}_t(2\partial_z\phi)  \,dA(z)
\end{aligned}
\end{equation}

Observe that $$ \begin{aligned}2&\Re(\partial_z\barbfv \partial_\barz D_t\bfv-\partial_\barz\barbfv\partial_z D_t\bfv)=D_t(\partial_z\barbfv \partial_\barz \bfv-\partial_\barz\barbfv\partial_z \bfv ) \\&
D_t^2(\partial_z\barbfv \partial_\barz \bfv-\partial_\barz\barbfv\partial_z \bfv )=
2\Re(\partial_zD_t\barbfv \partial_\barz D_t\bfv-\partial_\barz D_t\barbfv\partial_z D_t\bfv)\\&+
2\Re(\partial_z\barbfv \partial_\barz D_t^2\bfv-\partial_\barz\barbfv\partial_z D_t^2\bfv)
\end{aligned}
$$
we can rewrite the right hand side of \eqref{dtek11}, after applying integration by parts, as
\begin{equation}\label{dtek111}
\begin{aligned}
\frac {d}{dt}E_{D_t\barbfv} (t)&=10\Re\int_{\Omega(t)} D_tP\,(\partial_z{D_t\barbfv}\partial_\barz {D_t\bfv}-\partial_\barz{D_t\barbfv}\partial_z{D_t\bfv})     \,dA(z)\\&
+6\Re \int_{\Omega(t)}  D_t^{2}P \,D_t( \partial_z\barbfv \partial_\barz \bfv-\partial_\barz\barbfv\partial_z \bfv )  \,dA(z)\\&
-4\Re \int_{\Omega(t)}  D_tP \,D_t^2( \partial_z\barbfv \partial_\barz \bfv-\partial_\barz\barbfv\partial_z \bfv )  \,dA(z)\\&
-
4\Re\int_{\Omega(t)}  {D_t^{2}\bfv}\,   D^{2}_t(2\partial_z\phi)  \,dA(z).
\end{aligned}
\end{equation}
Observe that
\begin{equation}\label{dtek112}
\begin{aligned}
6&\Re \int_{\Omega(t)}  D_t^{2}P \,D_t( \partial_z\barbfv \partial_\barz \bfv-\partial_\barz\barbfv\partial_z \bfv )  \,dA(z)\\&
-4\Re \int_{\Omega(t)}  D_tP \,D_t^2( \partial_z\barbfv \partial_\barz \bfv-\partial_\barz\barbfv\partial_z \bfv )  \,dA(z)\\&=6\frac d{dt}\int_{\Omega(t)}  D_tP \,D_t( \partial_z\barbfv \partial_\barz \bfv-\partial_\barz\barbfv\partial_z \bfv )  \,dA(z)\\&-10\Re \int_{\Omega(t)}  D_tP \,D_t^2( \partial_z\barbfv \partial_\barz \bfv-\partial_\barz\barbfv\partial_z \bfv )  \,dA(z)
\end{aligned}
\end{equation}
and 
\begin{equation}\label{dtek113}
\begin{aligned}
&\Re \int_{\Omega(t)}  D_tP \,D_t^2( \partial_z\barbfv \partial_\barz \bfv-\partial_\barz\barbfv\partial_z \bfv )  \,dA(z)\\&=\Re \int_{\Omega(t)}  \Delta D_tP \Delta^{-1}\,D_t^2( \partial_z\barbfv \partial_\barz \bfv-\partial_\barz\barbfv\partial_z \bfv )  \,dA(z)\\&=
-4\Re \int_{\Omega(t)} D_t(\partial_\barz  \bfv \partial_z\barbfv -\partial_z  \bfv \partial_\barz\barbfv)\Delta^{-1}\,D_t^2( \partial_z\barbfv \partial_\barz \bfv-\partial_\barz\barbfv\partial_z \bfv )  \,dA(z)\\&-
4\Re \int_{\Omega(t)} \big(2 \partial_\barz \partial_z(\barbfv\partial_\barz\phi)+\partial_z\partial_\barz \barbfv D_t\bfv\big)
\Delta^{-1}\,D_t^2( \partial_z\barbfv \partial_\barz \bfv-\partial_\barz\barbfv\partial_z \bfv )  \,dA(z)
\\&=-2\frac d{dt}\int_{\Omega(t)} D_t(\partial_\barz  \bfv \partial_z\barbfv -\partial_z  \bfv \partial_\barz\barbfv)\Delta^{-1}\,D_t( \partial_z\barbfv \partial_\barz \bfv-\partial_\barz\barbfv\partial_z \bfv )  \,dA(z)\\&+2\int_{\Omega(t)} D_t(\partial_\barz  \bfv \partial_z\barbfv -\partial_z  \bfv \partial_\barz\barbfv)[D_t,\Delta^{-1}]\,D_t( \partial_z\barbfv \partial_\barz \bfv-\partial_\barz\barbfv\partial_z \bfv )  \,dA(z)\\&-
4\Re \int_{\Omega(t)} \big(2 \partial_\barz \partial_z(\barbfv\partial_\barz\phi)+\partial_z\partial_\barz \barbfv D_t\bfv\big)
\Delta^{-1}\,D_t^2( \partial_z\barbfv \partial_\barz \bfv-\partial_\barz\barbfv\partial_z \bfv )  \,dA(z);
\end{aligned}
\end{equation}
And
\begin{equation}\label{dtek114}
\begin{aligned}
&\Re\int_{\Omega(t)} D_tP\,(\partial_z{D_t\barbfv}\partial_\barz {D_t\bfv}-\partial_\barz{D_t\barbfv}\partial_z{D_t\bfv})     \,dA(z)\\=&\Re\int_{\Omega(t)} \Delta D_tP\Delta^{-1}\,(\partial_z{D_t\barbfv}\partial_\barz {D_t\bfv}-\partial_\barz{D_t\barbfv}\partial_z{D_t\bfv})     \,dA(z)\\&=-4
\Re\int_{\Omega(t)} D_t (\partial_\barz  \bfv \partial_z\barbfv -\partial_z  \bfv \partial_\barz\barbfv) \Delta^{-1}\,(\partial_z{D_t\barbfv}\partial_\barz {D_t\bfv}-\partial_\barz{D_t\barbfv}\partial_z{D_t\bfv})     \,dA(z)\\&-4
\Re\int_{\Omega(t)} D_t (\partial_\barz  D_t\bfv \partial_z\barbfv -\partial_z  D_t\bfv \partial_\barz\barbfv) \Delta^{-1}\,(\partial_z{\barbfv}\partial_\barz {D_t\bfv}-\partial_\barz{\barbfv}\partial_z{D_t\bfv})     \,dA(z)\\&+4
\Re\int_{\Omega(t)} D_t (\partial_\barz  D_t\bfv \partial_z\barbfv -\partial_z  D_t\bfv \partial_\barz\barbfv) \Delta^{-1}\,(\partial_z{\barbfv}\partial_\barz {D_t\bfv}-\partial_\barz{\barbfv}\partial_z{D_t\bfv})     \,dA(z)\\&-4\Re \int_{\Omega(t)} 
\big(2 \partial_\barz \partial_z(\barbfv\partial_\barz\phi)+\partial_z\partial_\barz \barbfv D_t\bfv\big)
\Delta^{-1}\,(\partial_z{D_t\barbfv}\partial_\barz {D_t\bfv}-\partial_\barz{D_t\barbfv}\partial_z{D_t\bfv})     \,dA(z)
\end{aligned}
\end{equation}
Observe that by \eqref{dtzex1},
\begin{equation}\label{dtek115}
\begin{aligned}
&-4
\Re\int_{\Omega(t)} D_t (\partial_\barz  \bfv \partial_z\barbfv -\partial_z  \bfv \partial_\barz\barbfv) \Delta^{-1}\,(\partial_z{D_t\barbfv}\partial_\barz {D_t\bfv}-\partial_\barz{D_t\barbfv}\partial_z{D_t\bfv})     \,dA(z)\\&-4
\Re\int_{\Omega(t)} D_t (\partial_\barz  D_t\bfv \partial_z\barbfv -\partial_z  D_t\bfv \partial_\barz\barbfv) \Delta^{-1}\,(\partial_z{\barbfv}\partial_\barz {D_t\bfv}-\partial_\barz{\barbfv}\partial_z{D_t\bfv})     \,dA(z)\\&=-2\frac d{dt}\int_{\Omega(t)}\big\{(\partial_\barz D_t\bfv \partial_zD_t \barbfv-\partial_zD_t\bfv \partial_\barz D_t \barbfv-\partial_\barz D_t^2\bfv \partial_z \barbfv+\partial_zD_t^2\bfv \partial_\barz  \barbfv)\Delta^{-1} (\partial_\barz\bfv \partial_z \barbfv-\partial_z\bfv \partial_\barz \barbfv)\\&+(\partial_\barz D_t\bfv \partial_z \barbfv-\partial_z D_t\bfv \partial_\barz  \barbfv)\Delta^{-1} D_t(\partial_\barz\bfv \partial_z \barbfv-\partial_z\bfv \partial_\barz \barbfv)\big\}\,dA\\&
+2\big(\int_{\Omega(t)}\big\{(\partial_\barz D_t\bfv \partial_z\mathcal P \barbfv-\partial_z D_t\bfv  \partial_\barz \mathcal P \barbfv-\partial_\barz \overline {\mathcal P D_t\barbfv } \partial_z \barbfv+\partial_z\overline {\mathcal P \D_t\barbfv } \partial_\barz  \barbfv)\Delta^{-1} (\partial_\barz\bfv \partial_z \barbfv-\partial_z\bfv \partial_\barz \barbfv)\\&+(\partial_\barz D_t\bfv\partial_z \barbfv-\partial_z D_t\bfv \partial_\barz  \barbfv)\Delta^{-1} (\partial_\barz\bfv \partial_z \mathcal P \barbfv-\partial_z\bfv\partial_\barz \mathcal P \barbfv-\partial_\barz\bar {\mathcal P \barbfv} \partial_z   \barbfv+\partial_z\bar {\mathcal P \barbfv} \partial_\barz  \barbfv )\big\}\,dA
\\&+\int_{\Omega(t)}(\partial_\barz D_t\bfv \partial_z \barbfv-\partial_z D_t\bfv \partial_\barz  \barbfv)[\mathcal D, \Delta^{-1} ](\partial_\barz\bfv \partial_z \barbfv-\partial_z\bfv \partial_\barz \barbfv)\,dA
\\&+
\int_{\Omega(t)}\big\{(\partial_\barz D_t\bfv \partial_zD_t \barbfv-\partial_z D_t\bfv \partial_\barz D_t \barbfv-\partial_\barz D_t^2\bfv \partial_z \barbfv+\partial_zD_t^2\bfv \partial_\barz  \barbfv)[D_t, \Delta^{-1} ](\partial_\barz\bfv \partial_z \barbfv-\partial_z\bfv \partial_\barz \barbfv)\\&+(\partial_\barz D_t\bfv \partial_z \barbfv-\partial_z D_t\bfv \partial_\barz  \barbfv)[D_t,\Delta^{-1}] D_t(\partial_\barz\bfv \partial_z \barbfv-\partial_z\bfv \partial_\barz \barbfv)\big\}\,dA\big),\end{aligned}
\end{equation}
and
\begin{equation}\label{dtek116}
\begin{aligned}
&4
\Re\int_{\Omega(t)} D_t (\partial_\barz  D_t\bfv \partial_z\barbfv -\partial_z  D_t\bfv \partial_\barz\barbfv) \Delta^{-1}\,(\partial_z{\barbfv}\partial_\barz {D_t\bfv}-\partial_\barz{\barbfv}\partial_z{D_t\bfv})     \,dA(z)
\\&=2\frac d{dt}\int_{\Omega(t)}  (\partial_\barz  D_t\bfv \partial_z\barbfv -\partial_z  D_t\bfv \partial_\barz\barbfv) \Delta^{-1}\,(\partial_z{\barbfv}\partial_\barz {D_t\bfv}-\partial_\barz{\barbfv}\partial_z{D_t\bfv})     \,dA\\&-2\int_{\Omega(t)}  (\partial_\barz  D_t\bfv \partial_z\barbfv -\partial_z  D_t\bfv \partial_\barz\barbfv) [D_t, \Delta^{-1}]\,(\partial_z{\barbfv}\partial_\barz {D_t\bfv}-\partial_\barz{\barbfv}\partial_z{D_t\bfv})     \,dA
\end{aligned}
\end{equation}
Gathering \eqref{dtek111}-\eqref{dtek116} we obtain
$$
\begin{aligned}
\frac {d}{dt}\big(&E_{D_t\barbfv} (t)
-6\int_{\Omega(t)}  D_tP \,D_t( \partial_z\barbfv \partial_\barz \bfv-\partial_\barz\barbfv\partial_z \bfv )  \,dA(z)\\&-20\int_{\Omega(t)} D_t(\partial_\barz  \bfv \partial_z\barbfv -\partial_z  \bfv \partial_\barz\barbfv)\Delta^{-1}\,D_t( \partial_z\barbfv \partial_\barz \bfv-\partial_\barz\barbfv\partial_z \bfv )  \,dA(z)
\\&+20\int_{\Omega(t)}\big\{(\partial_\barz D_t\bfv \partial_zD_t \barbfv-\partial_zD_t\bfv \partial_\barz D_t \barbfv-\partial_\barz D_t^2\bfv \partial_z \barbfv+\partial_zD_t^2\bfv \partial_\barz  \barbfv)\Delta^{-1} (\partial_\barz\bfv \partial_z \barbfv-\partial_z\bfv \partial_\barz \barbfv)\\&+(\partial_\barz D_t\bfv \partial_z \barbfv-\partial_z D_t\bfv \partial_\barz  \barbfv)\Delta^{-1} D_t(\partial_\barz\bfv \partial_z \barbfv-\partial_z\bfv \partial_\barz \barbfv)\big\}\,dA
\\&-20\int_{\Omega(t)}  (\partial_\barz  D_t\bfv \partial_z\barbfv -\partial_z  D_t\bfv \partial_\barz\barbfv) \Delta^{-1}\,(\partial_z{\barbfv}\partial_\barz {D_t\bfv}-\partial_\barz{\barbfv}\partial_z{D_t\bfv})     \,dA\big)\\&=\mathcal R_1;
\end{aligned}
$$
simplifying the terms in $\big(\cdot\big)$, writing out $\mathcal R_1$ and incorporating \eqref{dtvphi} we get
\begin{equation}
\begin{aligned}
\frac {d}{dt}\big(&E_{D_t\barbfv} (t)+
48\Re\int_{\Omega(t)}  \Delta^{-1} (\partial_z\barbfv\partial_\barz^2\phi-\partial_\barz\partial_z\barbfv\partial_\barz P) \,D_t( \partial_z\barbfv \partial_\barz \bfv-\partial_\barz\barbfv\partial_z \bfv )  \,dA(z)\\&+4\int_{\Omega(t)} D_t(\partial_\barz  \bfv \partial_z\barbfv -\partial_z  \bfv \partial_\barz\barbfv)\Delta^{-1}\,D_t( \partial_z\barbfv \partial_\barz \bfv-\partial_\barz\barbfv\partial_z \bfv )  \,dA(z)
\\&+20\int_{\Omega(t)}\big\{(\partial_\barz D_t\bfv \partial_zD_t \barbfv-\partial_zD_t\bfv \partial_\barz D_t \barbfv-\partial_\barz D_t^2\bfv \partial_z \barbfv+\partial_zD_t^2\bfv \partial_\barz  \barbfv)\Delta^{-1} (\partial_\barz\bfv \partial_z \barbfv-\partial_z\bfv \partial_\barz \barbfv)\\&+(\partial_\barz D_t\bfv \partial_z \barbfv-\partial_z D_t\bfv \partial_\barz  \barbfv)\Delta^{-1} (\partial_\barz\bfv \partial_z D_t\barbfv-\partial_z\bfv \partial_\barz D_t\barbfv)\big\}\,dA\\&-\frac12\Re\int_{\Omega(t)}\int_{\Omega(t)}\frac{(D_t\bfv(z,t)-D_t\bfv(z',t))^2}{(z-z')^2}\,dA(z')\,dA(z)
\big)\\&=\mathcal R_1+\mathcal R_2,
\end{aligned}
\end{equation}
where
$$
\begin{aligned}
\mathcal R_1&=-20\int_{\Omega(t)} D_t(\partial_\barz  \bfv \partial_z\barbfv -\partial_z  \bfv \partial_\barz\barbfv)[D_t,\Delta^{-1}]\,D_t( \partial_z\barbfv \partial_\barz \bfv-\partial_\barz\barbfv\partial_z \bfv )  \,dA(z)\\&
+40\Re \int_{\Omega(t)} 
\big(2 \partial_\barz \partial_z(\barbfv\partial_\barz\phi)+\partial_z\partial_\barz \barbfv D_t\bfv\big)
\Delta^{-1}\,D_t^2( \partial_z\barbfv \partial_\barz \bfv-\partial_\barz\barbfv\partial_z \bfv )  \,dA(z)\\&-20\int_{\Omega(t)}  (\partial_\barz  D_t\bfv \partial_z\barbfv -\partial_z  D_t\bfv \partial_\barz\barbfv) [D_t, \Delta^{-1}]\,(\partial_z{\barbfv}\partial_\barz {D_t\bfv}-\partial_\barz{\barbfv}\partial_z{D_t\bfv})     \,dA\\&
+20\big(\int_{\Omega(t)}\big\{(\partial_\barz D_t\bfv \partial_z\mathcal P \barbfv-\partial_z D_t\bfv  \partial_\barz \mathcal P \barbfv-\partial_\barz \overline {\mathcal P D_t\barbfv } \partial_z \barbfv+\partial_z\overline {\mathcal P \D_t\barbfv } \partial_\barz  \barbfv)\Delta^{-1} (\partial_\barz\bfv \partial_z \barbfv-\partial_z\bfv \partial_\barz \barbfv)\\&+(\partial_\barz D_t\bfv\partial_z \barbfv-\partial_z D_t\bfv \partial_\barz  \barbfv)\Delta^{-1} (\partial_\barz\bfv \partial_z \mathcal P \barbfv-\partial_z\bfv\partial_\barz \mathcal P \barbfv-\partial_\barz\bar {\mathcal P \barbfv} \partial_z   \barbfv+\partial_z\bar {\mathcal P \barbfv} \partial_\barz  \barbfv )\big\}\,dA
\\&+\int_{\Omega(t)}(\partial_\barz D_t\bfv \partial_z \barbfv-\partial_z D_t\bfv \partial_\barz  \barbfv)[\mathcal D, \Delta^{-1} ](\partial_\barz\bfv \partial_z \barbfv-\partial_z\bfv \partial_\barz \barbfv)\,dA
\\&+
\int_{\Omega(t)}\big\{(\partial_\barz D_t\bfv \partial_zD_t \barbfv-\partial_z D_t\bfv \partial_\barz D_t \barbfv-\partial_\barz D_t^2\bfv \partial_z \barbfv+\partial_zD_t^2\bfv \partial_\barz  \barbfv)[D_t, \Delta^{-1} ](\partial_\barz\bfv \partial_z \barbfv-\partial_z\bfv \partial_\barz \barbfv)\\&+(\partial_\barz D_t\bfv \partial_z \barbfv-\partial_z D_t\bfv \partial_\barz  \barbfv)[D_t,\Delta^{-1}] D_t(\partial_\barz\bfv \partial_z \barbfv-\partial_z\bfv \partial_\barz \barbfv)\big\}\,dA\big)
\\&-40\Re \int_{\Omega(t)} 
\big(2 \partial_\barz \partial_z(\barbfv\partial_\barz\phi)+\partial_z\partial_\barz \barbfv D_t\bfv\big)
\Delta^{-1}\,(\partial_z{D_t\barbfv}\partial_\barz {D_t\bfv}-\partial_\barz{D_t\barbfv}\partial_z{D_t\bfv})     \,dA(z),
\end{aligned}
$$
$$
\begin{aligned}\mathcal R_2&=
\int_{\Omega(t)}\int_{\Omega(t)}\frac{(D_t\bfv(z,t)-D_t\bfv(z',t))^2(\bfv(z,t)-\bfv(z',t))}{(z-z')^3}\,dA(z')\,dA(z)\\&-2\int_{\Omega}\int_{\Omega}\frac{(D_t^{2}(\bfv(z,t)-D_t^{2}\bfv(z',t))(\bfv(z,t)-\bfv(z',t))^2}{(z-z')^3}\,dA(z')\,dA(z)
\end{aligned}
$$
It is clear that by the results in \S\ref{gravity} and \eqref{laplace-boundary}, when the vorticity $2\Im(\partial_z\bfv)=0$, $\mathcal R_1, \mathcal R_2$ are quintic.

\subsection{Appendixes I}\label{A1}

Let $\mathcal P= D_t^2
+\mathcal D$, where  $\mathcal D=-2\partial_\barz P\partial_z+2\partial_z P\partial_\barz$.
\begin{lemma}
1. We have \begin{equation}\label{dtz}
[\partial_z, D_t]f=\partial_z\bfv \partial_z f+ \partial_z\barbfv \partial_\barz f=-\partial_\barz\barbfv\partial_z f+ \partial_z\barbfv \partial_\barz f; 
\end{equation}
2. for real valued $f$, 
\begin{equation}\label{dtzzbar}
\begin{aligned}[D_t,\Delta^{-1}]f&=-\Delta^{-1}[D_t,\Delta]\Delta^{-1}f\\
[\partial_z\partial_\barz,D_t]f&=2\Re\partial_\barz(\partial_z\bar\bfv\partial_\barz f);
\end{aligned}
\end{equation}
3. 
\begin{equation}\label{dtzz}
D_t(-\partial_\barz g\partial_z f+ \partial_z g \partial_\barz f)= -\partial_\barz D_tg\partial_z f+ \partial_z D_tg \partial_\barz f-\partial_\barz g\partial_z D_t f+ \partial_z g \partial_\barz D_t f
\end{equation}
\begin{equation}\label{dzz}
\mathcal D(-\partial_\barz g\partial_z f+ \partial_z g \partial_\barz f)= -\partial_\barz \mathcal Dg\partial_z f+ \partial_z \mathcal Dg \partial_\barz f-\partial_\barz g\partial_z \mathcal D f+ \partial_z g \partial_\barz \mathcal D f
\end{equation}

4.
\begin{equation}\label{dtmain}
[D_t,  D_t^2 -2\partial_\barz P\partial_z+2\partial_z P\partial_\barz]f= -2\partial_\barz D_tP\partial_zf+2\partial_z D_tP\partial_\barz f
\end{equation}

\end{lemma}
\begin{proof}
\eqref{dtz} is straight forward  from the product rule. \eqref{dtzzbar} follows from \eqref{dtz} as follows:
$$
\begin{aligned}
[\partial_z\partial_\barz,D_t]f&= \partial_z[\partial_\barz,D_t]f+[\partial_z,D_t]\partial_\barz f\\
&=\partial_z(\partial_\barz\bfv\partial_z f+\partial_\barz\barbfv \partial_\barz f)+(\partial_z\bfv\partial_z \partial_\barz f+ \partial_z\barbfv \partial_\barz \partial_\barz f)\\
&=2\Re\partial_\barz(\partial_z\bar\bfv\partial_\barz f);
\end{aligned}
$$
\eqref{dtzz} again follows from the product rule and \eqref{dtz}, because
$$
\begin{aligned}&[\partial_\barz, D_t]g\partial_z f-[\partial_z, D_t]g\partial_\barz f+\partial_\barz g[\partial_z, D_t]f-\partial_z g[\partial_\barz, D_t]f\\&
=(\partial_\barz\bfv\partial_zg+\partial_\barz\barbfv\partial_\barz g)\partial_z f-(\partial_z\bfv\partial_zg+\partial_z\barbfv\partial_\barz g)\partial_\barz f\\&
+\partial_\barz g(\partial_z\bfv\partial_zf+\partial_z\barbfv\partial_\barz f)-\partial_z g(\partial_\barz\bfv\partial_zf+\partial_\barz\barbfv\partial_\barz f)\\&=0,
\end{aligned}
$$
and \eqref{dzz} follows from the product rule and 
$$
\begin{aligned}&[\partial_\barz, \mathcal D]g\partial_z f-[\partial_z, \mathcal D]g\partial_\barz f+\partial_\barz g[\partial_z, \mathcal D]f-\partial_z g[\partial_\barz, \mathcal D]f\\&
=(-2\partial_\barz^2 P\partial_zg+2\partial_\barz\partial_z P\partial_\barz g)\partial_z f-(-2\partial_z\partial_\barz P \partial_zg+2\partial_z^2 P\partial_\barz g)\partial_\barz f\\&
+\partial_\barz g(-2\partial_z\partial_\barz P\partial_zf+2\partial_z^2 P\partial_\barz f)-\partial_z g(-2\partial_\barz^2 P\partial_zf+2\partial_\barz\partial_z P\partial_\barz f)\\&=0.
\end{aligned}
$$
\eqref{dtmain} is a consequence of \eqref{dtzz}. 
\end{proof}

\begin{lemma}\label{dtchange}
We have

1. 
\begin{equation}\label{prep}
D_t^2(\bar h g)=2D_t(D_t\bar h g)+\bar h D_t^2 g-D_t^2\bar h g
\end{equation}
\begin{equation}\label{prepz}
\begin{aligned}
&D_t^2(\partial_\barz\bar h \partial_z g-\partial_z\bar h \partial_\barz g)
=2D_t(\partial_\barz D_t\bar h \partial_z g-\partial_zD_t\bar h \partial_\barz g)\\&
+(\partial_\barz\bar h \partial_z D_t^2 g-\partial_z\bar h \partial_\barz D_t^2 g-\partial_\barz D_t^2\bar {h} \partial_z   g+\partial_z D_t^2\bar {h} \partial_\barz  g )
\end{aligned}
\end{equation}
2. \begin{equation}\label{dtzex1}
\begin{aligned}
\frac d{dt}\int_{\Omega(t)}&\big\{(\partial_\barz\bar f \partial_zD_t q-\partial_z\bar f \partial_\barz D_t q-\partial_\barz D_t\bar f \partial_z q+\partial_zD_t\bar f \partial_\barz  q)\Delta^{-1} (\partial_\barz\bar h \partial_z g-\partial_z\bar h \partial_\barz g)\\&+(\partial_\barz\bar f \partial_z q-\partial_z\bar f \partial_\barz  q)\Delta^{-1} D_t(\partial_\barz\bar h \partial_z g-\partial_z\bar h \partial_\barz g)\big\}\,dA\\&=2\int_{\Omega(t)}\big\{(\partial_\barz\bar f \partial_zD_t q-\partial_z\bar f \partial_\barz D_t q)\Delta^{-1}D_t (\partial_\barz\bar h \partial_z g-\partial_z\bar h \partial_\barz g)\\&+(\partial_\barz\bar f \partial_z q-\partial_z\bar f \partial_\barz  q)\Delta^{-1} D_t(\partial_\barz D_t\bar h \partial_z g-\partial_zD_t\bar h \partial_\barz g)\big\}\,dA\\&+
\int_{\Omega(t)}\big\{(\partial_\barz\bar f \partial_z\mathcal P q-\partial_z\bar f \partial_\barz \mathcal P q-\partial_\barz \overline {\mathcal P f} \partial_z q+\partial_z\overline {\mathcal P f} \partial_\barz  q)\Delta^{-1} (\partial_\barz\bar h \partial_z g-\partial_z\bar h \partial_\barz g)\\&+(\partial_\barz\bar f \partial_z q-\partial_z\bar f \partial_\barz  q)\Delta^{-1} (\partial_\barz\bar h \partial_z \mathcal P g-\partial_z\bar h \partial_\barz \mathcal P g-\partial_\barz\bar {\mathcal P h} \partial_z   g+\partial_z\bar {\mathcal P h} \partial_\barz  g )\big\}\,dA
\\&+\int_{\Omega(t)}(\partial_\barz\bar f \partial_z q-\partial_z\bar f \partial_\barz  q)[\mathcal D, \Delta^{-1} ](\partial_\barz\bar h \partial_z g-\partial_z\bar h \partial_\barz g)\,dA
\\&+
\int_{\Omega(t)}\big\{(\partial_\barz\bar f \partial_zD_t q-\partial_z\bar f \partial_\barz D_t q-\partial_\barz D_t\bar f \partial_z q+\partial_zD_t\bar f \partial_\barz  q)[D_t, \Delta^{-1} ](\partial_\barz\bar h \partial_z g-\partial_z\bar h \partial_\barz g)\\&+(\partial_\barz\bar f \partial_z q-\partial_z\bar f \partial_\barz  q)[D_t,\Delta^{-1}] D_t(\partial_\barz\bar h \partial_z g-\partial_z\bar h \partial_\barz g)\big\}\,dA
\end{aligned}
\end{equation}

\end{lemma}
\begin{proof}
\eqref{prep} straight forwardly follows from the product rule, and  \eqref{prepz} follows similarly from  the product rule \eqref{dtzz}.  \eqref{dtzex1} is straight forward from the product rules \eqref{dtzz}, \eqref{prepz}  and integration by parts. 
We omit the details.

\end{proof}

 \begin{lemma}\label{gdtchange}
 
 \begin{equation}\label{gdtzex1}
\begin{aligned}
&\frac d{dt}\int_{\Omega(t)}\big\{D_t^n(\partial_\barz\bar f \partial_zD_t q-\partial_z\bar f \partial_\barz D_t q-\partial_\barz D_t\bar f \partial_z q+\partial_zD_t\bar f \partial_\barz  q)\Delta^{-1} D_t^l(\partial_\barz\bar h \partial_z g-\partial_z\bar h \partial_\barz g)\\&+D_t^n(\partial_\barz\bar f \partial_z q-\partial_z\bar f \partial_\barz  q)\Delta^{-1} D_t^{l+1}(\partial_\barz\bar h \partial_z g-\partial_z\bar h \partial_\barz g)\big\}\,dA\\&=2\int_{\Omega(t)}\big\{D_t^n(\partial_\barz\bar f \partial_zD_t q-\partial_z\bar f \partial_\barz D_t q)\Delta^{-1}D_t^{l+1} (\partial_\barz\bar h \partial_z g-\partial_z\bar h \partial_\barz g)\\&+D_t^n(\partial_\barz\bar f \partial_z q-\partial_z\bar f \partial_\barz  q)\Delta^{-1} D_t^{l+1}(\partial_\barz D_t\bar h \partial_z g-\partial_zD_t\bar h \partial_\barz g)\big\}\,dA\\&+\sum_{j=0}^n C_n^j
\int_{\Omega(t)}\big\{\Delta^{-1} D_t^l(\partial_\barz \bar  h \partial_z  g-\partial_z  \bar h \partial_\barz  g)\times\\&(\partial_\barz D_t^j\bar f \partial_z\mathcal P D_t^{n-j}q-\partial_z D_t^j \bar f \partial_\barz \mathcal P D_t^{n-j}q-\partial_\barz \overline {\mathcal P D_t^jf} \partial_z D_t^{n-j} q+\partial_z\overline {\mathcal P D_t^j f} \partial_\barz D_t^{n-j} q)\big\}\,dA
\\&+\sum_{k=0}^l C_l^k
\int_{\Omega(t)}\big\{
D_t^n(\partial_\barz  \bar f \partial_z  q-\partial_z\bar  f \partial_\barz  q)\times\\&\Delta^{-1} (\partial_\barz D_t^k \bar h \partial_z \mathcal P D_t^{l-k} g-\partial_z D_t^k\bar h \partial_\barz \mathcal P D_t^{l-k} g-\partial_\barz\bar {\mathcal P D_t^k h} \partial_z   D_t^{l-k} g+\partial_z\bar {\mathcal P D_t^k h} \partial_\barz D_t^{l-k} g )\big\}\,dA
\\&+\int_{\Omega(t)}D_t^n(\partial_\barz\bar f \partial_z q-\partial_z\bar f \partial_\barz  q)[\mathcal D, \Delta^{-1} ]D_t^l(\partial_\barz\bar h \partial_z g-\partial_z\bar h \partial_\barz g)\,dA
\\&+
\int_{\Omega(t)}\big\{D_t^n(\partial_\barz\bar f \partial_zD_t q-\partial_z\bar f \partial_\barz D_t q-\partial_\barz D_t\bar f \partial_z q+\partial_zD_t\bar f \partial_\barz  q)[D_t, \Delta^{-1} ]D_t^l(\partial_\barz\bar h \partial_z g-\partial_z\bar h \partial_\barz g)\\&+D_t^n(\partial_\barz\bar f \partial_z q-\partial_z\bar f \partial_\barz  q)[D_t,\Delta^{-1}] D_t^{l+1}(\partial_\barz\bar h \partial_z g-\partial_z\bar h \partial_\barz g)\big\}\,dA,
\end{aligned}
\end{equation}
where $C_l^k=\frac {l!}{k! (l-k)!}$.
 \end{lemma}
 We know by Leibniz rule, 
 $$D_t^l(fg)=\sum_{k=0}^l C_l^k D_t^k f D_t^{l-k} g$$
 where $C_l^k=\frac {l!}{k! (l-k)!}$. \eqref{gdtzex1} follows from the generalized Leibniz rule for products \eqref{dtzz} and \eqref{dtzex1}. 

 The following Lemma is an easy consequence of the Green's Representation Formula. We can use it to make connections of the results in this paper and the previous work \cite{wu5} and understand the orders of the quantities involved in \eqref{zzbardtp}, \eqref{dkp} and in the energy identity \eqref{dtek1}. 
 
 \begin{lemma}\label{laplace}
1.  Let $\Omega\subset \mathbb R^n$ be a domain,  $\bfn$ the outward unit normal to $\partial\Omega$,  and $\bfG$ be the Green function for the Dirichlet problem of the Laplace equation on $\Omega$. 
  Assume $u$, $v$ and $q$ satisfies 
 \begin{equation}\label{1.52}
 \begin{aligned}
&\Delta q=-\Delta (u v)\quad \text{in }\Omega,\qquad q=0\quad\text{on }\partial\Omega;\\&
\Delta u=f,\quad\Delta v=g\quad \text{in }\Omega.
\end{aligned}
 \end{equation}
 Then
 \begin{equation}\label{laplace-boundary}
 \begin{aligned}
 q(\bfx)&=\int_{\partial\Omega}  \frac{\partial}{\partial\bfn'}G(\bfx,\bfx') (u(\bfx')-u(\bfx))({v}(\bfx')-{v}(\bfx))\,ds(\bfx')\\&-u(\bfx)\int_{\Omega}\bfG(\bfx,\bfx')g(\bfx')\,dV-v(\bfx)\int_{\Omega}\bfG(\bfx,\bfx')f(\bfx')\,dV
 \qquad\text{for } \bfx\in\Omega
 \end{aligned}
 \end{equation}
 
 2. Let $\Omega\subset \mathbb R^2$.  Assume $u$, $v$ and  $u_1$, $v_1$ are holomorphic functions on $\Omega$, and $q$, $q_1$ satisfy 
 \begin{equation}\label{1.54}
 \begin{aligned}
 &\Delta q=-\Delta (u \bar{v})\quad \text{in }\Omega,\qquad q=0\quad\text{on }\partial\Omega.
\\&
\Delta q_1=-\Delta (u_1 \bar{v}_1)\quad \text{in }\Omega,\qquad q_1=0\quad\text{on }\partial\Omega.
\end{aligned}
 \end{equation}
Then
\begin{equation}\label{laplace-double}
\begin{aligned}
&\int_\Omega \Delta q(z) q_1(z)\,dA(z)\\&=\frac14\int_{\partial\Omega}\int_{\partial\Omega}\frac{\partial^2}{\partial\bfn\partial\bfn'}G(z,z') (u(z')-u(z))(\bar{v}(z')-\bar{v}(z))(u_1(z')-u_1(z))(\bar{v}_1(z')-\bar{v}_1(z))\,ds(z)
\,ds(z')
\end{aligned}
\end{equation}
 
 \end{lemma}
 
  \begin{proof}
  Assume $q$ satisfies \eqref{1.52}, and $u$, $v$ are harmonic in $\Omega$.  By Green's representation formula, we have 
  $$
  \begin{aligned}
  q(\bfx)&+u(\bfx)v(\bfx)=\int_{\partial\Omega}\frac{\partial}{\partial\bfn'}\bfG(\bfx,\bfx') u(\bfx')v(\bfx')\,ds(\bfx'),\\&
  u(\bfx)=\int_{\partial\Omega}\frac{\partial}{\partial\bfn'}\bfG(\bfx,\bfx') u(\bfx')\,ds(\bfx')+\int_{\Omega}\bfG(\bfx,\bfx')f(\bfx')\,dV,\\&
  v(\bfx)=\int_{\partial\Omega}\frac{\partial}{\partial\bfn'}\bfG(\bfx,\bfx') v(\bfx')\,ds(\bfx')+\int_{\Omega}\bfG(\bfx,\bfx')g(\bfx')\,dV.\qquad\text{for }\bfx\in\Omega
  \end{aligned}
  $$
  From here \eqref{laplace-boundary} straightforwardly follows. 
  
  We note that by Green's representation formula it also holds
  $$q(\bfx)=-\int_{\Omega} \bfG(\bfx,\bfx') \Delta( uv)(\bfx')\,dV(\bfx')\qquad\text{for }\bfx\in\Omega$$
  so
  \begin{equation}\label{green-identity}
  -\int_{\Omega} \bfG(\bfx,\bfx') \Delta( uv)(\bfx')\,dV(\bfx')= \int_{\partial\Omega}\frac{\partial}{\partial\bfn'}\bfG(\bfx,\bfx')( u(\bfx')-u(\bfx))(v(\bfx')-v(\bfx))\,ds(\bfx'),
  \end{equation}
  and
   \begin{equation}\label{green-identity-nd}
  -\int_{\Omega}\frac{\partial}{\partial\bfn} \bfG(\bfx,\bfx') \Delta( uv)(\bfx')\,dV(\bfx')= \int_{\partial\Omega}\frac{\partial^2}{\partial\bfn\partial\bfn'}\bfG(\bfx,\bfx')( u(\bfx')-u(\bfx))(v(\bfx')-v(\bfx))\,ds(\bfx').
  \end{equation}
  
  We now proceed to prove \eqref{laplace-double}. By symmetry, 
  it suffices to show  for the case $q=q_1$, $u=u_1$, and $v=v_1$. Assume $q$ satisfies \eqref{1.54}, where $u,v$ are holomorphic functions on $\Omega$, so we can write $\Delta(u\bar{v})=4\partial_zu\partial_\barz\bar{v}$,
  and by \eqref{laplace-boundary},
  $$\begin{aligned}&\int_\Omega \Delta q(z) q(z)\,dA(z)\\& =-4\int_{\partial\Omega}\int_\Omega \frac{\partial}{\partial\bfn'}\bfG(z,z')( u(z')-u(z))(\bar v(z')-\bar v(z)) \partial_z u(z)\partial_\barz\bar v(z)\,dA(z)\,ds(z')\\&=-\int_{\partial\Omega}\int_\Omega \frac{\partial}{\partial\bfn'}\bfG(z,z')\partial_z( u(z)-u(z'))^2\partial_\barz(\bar v(z)-\bar v(z'))^2 \,dA(z)\,ds(z');
    \end{aligned} 
    $$
we know for fixed $z'$, $(u(z)-u(z'))^2$, and $(v(z)-v(z'))^2$ are holomorphic functions on $\Omega$, so by \eqref{green-identity-nd}, 
$$\begin{aligned}&\int_\Omega \Delta q(z) q(z)\,dA(z)\\&=-\int_{\partial\Omega}\int_\Omega \frac{\partial}{\partial\bfn'}\bfG(z,z')\partial_z( u(z)-u(z'))^2\partial_\barz(\bar v(z)-\bar v(z'))^2 \,dA(z)\,ds(z')\\&=\frac14\int_{\partial\Omega}\int_{\partial\Omega} \frac{\partial^2}{\partial\bfn'\partial\bfn}\bfG(z,z')( u(z)-u(z'))^2(\bar v(z)-\bar v(z'))^2 \,ds(z)\,ds(z').
    \end{aligned} 
    $$

  \end{proof}

\section{The three dimensional water wave equations}\label{3dwater}

\subsection{Notation} We use Einstein summation conventions in this section. We write $\partial_{x_j}=\partial_j=\partial^j$, and $a_j=a^j$. $a_jb^j=\sum_{j=1}^3a_jb_j$.

\subsection{The Main Equations}\label{main eq-3d}

The motion of the interface separating a body  of incompressible inviscid fluid   from the vacuum in $\mathbb R^3$, subject to the gravitational force $\bfg=(0,0,-1)$ and neglecting surface tension,  is described by 

\begin{align}\label{main eq 3d}
\begin{cases}
D_t\bfv=-\nabla P+\bfg\quad&\mbox{in}\quad \Omega(t), \\
\textrm{div}\,\bfv=0,
\quad &\mbox{in}\quad \Omega(t),\\
P=0\quad &\textrm{on}\quad \partial\Omega(t),
\end{cases}
\end{align}
where $\bfv$ is the fluid velocity, $P$ is the pressure, 
$D_t=\partial_t+\bfv\cdot\nabla$ is the material derivative, and $\Omega(t)$ is the  fluid domain.

Applying $D_t$ to the first equation in \eqref{main eq 3d} and using identities \eqref{dtd}-\eqref{dtdv} yield the quasilinear equation 
\begin{equation}\label{quasi3}
D_t^2\bfv -(\nabla P\times\nabla)\times\bfv=-\nabla D_tP.
\end{equation}
Applying $\text{div}$  to the first equation of \eqref{main eq 3d} and using \eqref{dtd}  gives
\begin{equation}\label{deltap}
-\Delta P=\partial_k\bfv^j\partial_j\bfv^k
\end{equation}\footnote{$-\Delta P=\partial_k\bfv^j\partial_j\bfv^k=\partial_k\bfv^j\partial^k\bfv_j-|\text{curl}\bfv|^2$}
and applying \eqref{dtdelta} to \eqref{deltap} we obtain
\begin{equation}\label{deltadtp}
\begin{aligned}
-\Delta D_tP&=D_t( \partial_k\bfv^j\partial_j\bfv^k  ) -2\partial_k\bfv^j\partial^k\partial_j P-\Delta\bfv\cdot\nabla P
\\&=D_t( \partial_k\bfv^j\partial^j\bfv_k)
 +2\partial_k\bfv^j\partial^jD_t\bfv_k-\Delta\bfv\cdot\nabla P\\&=
 2D_t( \partial_k\bfv^j\partial^j\bfv_k-\partial_j\bfv^j\partial^k\bfv_k)+2\partial_k\bfv^j(\partial_j\bfv\cdot\nabla)\bfv^k-\Delta\bfv\cdot\nabla P,
\end{aligned}
\end{equation}
here we used the first two equations in \eqref{main eq 3d}.

\subsection{The Sequence of Equations}\label{seq of eq-3d}

 Let
$$G_k=(D_t^2 -(\nabla P\times \nabla)\times)D_t^k\bfv,$$
so $$G_0=    -\nabla D_tP.  $$
We know 
 $$
 \begin{aligned}
 G_{k+1}&=\sum_{j=0}^k D_t^{k-j}(G_{j+1}-D_tG_j)+D_t^{k+1}G_0
 \end{aligned}
 $$
 where by \eqref{dtmain3},
\begin{equation}\label{recur3}
\begin{aligned}
G_{j+1}-D_tG_j&=[D_t,(\nabla P\times\nabla)\times]D_t^j\bfv
\\&=(\nabla D_tP\times \nabla)\times D_t^j\bfv-
\nabla P\cdot\begin{pmatrix}\nabla D_t^j\bfv_2\times\nabla \bfv_3-\nabla D_t^j\bfv_3\times\nabla \bfv_2\\\nabla D_t^j\bfv_3\times\nabla \bfv_1-\nabla D_t^j\bfv_1\times\nabla \bfv_3\\
\nabla D_t^j\bfv_1\times\nabla \bfv_2-\nabla D_t^j\bfv_2\times\nabla \bfv_1
\end{pmatrix}
\end{aligned}
\end{equation}
 and by \eqref{dtd}-\eqref{dtdv}, and \eqref{main eq 3d}, 
 $$\begin{aligned}
 -D_t^{k+1}G_0=D_t^{k+1}(\nabla D_tP)&=\nabla D_t^{k+2}P+\sum_{j=0}^k D_t^{k-j}[D_t, \nabla]D_t^{j+1}P\\&=
 \nabla D_t^{k+2}P-\sum_{j=0}^k D_t^{k-j} \big((\nabla D_t^{j+1}P\times\nabla)\times\bfv \big),
 \end{aligned}$$
 therefore
 \begin{equation}\label{gk-3d}
 \begin{aligned}
 G_{k+1}&=\sum_{j=0}^k D_t^{k-j}([D_t,(\nabla P\times\nabla)\times]D_t^j\bfv)
 +\sum_{j=0}^k D_t^{k-j} \big((\nabla D_t^{j+1}P\times\nabla)\times\bfv \big)
  -\nabla D_t^{k+2}P
  \\&=\sum_{j=0}^k D_t^{k-j}\big((\nabla D_tP\times \nabla)\times D_t^j\bfv-
\nabla P\cdot\begin{pmatrix}\nabla D_t^j\bfv_2\times\nabla \bfv_3-\nabla D_t^j\bfv_3\times\nabla \bfv_2\\\nabla D_t^j\bfv_3\times\nabla \bfv_1-\nabla D_t^j\bfv_1\times\nabla \bfv_3\\
\nabla D_t^j\bfv_1\times\nabla \bfv_2-\nabla D_t^j\bfv_2\times\nabla \bfv_1
\end{pmatrix}
  \big)\\&+\sum_{j=0}^k D_t^{k-j} \big((\nabla D_t^{j+1}P\times\nabla)\times\bfv \big)
  -\nabla D_t^{k+2}P
 \end{aligned}
 \end{equation}
 where by \eqref{dtdelta}, \eqref{deltadtp},
\begin{equation}\label{dkp3}
\begin{aligned}
\Delta D_t^{k+2}P&=\sum_{j=0}^k D_t^{k-j}[\Delta, D_t]D_t^{j+1}P+D_t^{k+1}\Delta D_tP\\&
=\sum_{j=0}^k D_t^{k-j}\big( 2 \partial^j\bfv\cdot\nabla \partial_j D_t^{j+1}P+\Delta\bfv\cdot\nabla  D_t^{j+1}P\big)
+D_t^{k+1}\Delta D_tP\\&=-2D_t^{k+2}( \partial_i\bfv^j\partial^j\bfv_i-\partial_j\bfv^j\partial^i\bfv_i)-D_t^{k+1}\big(2\partial_i\bfv^j(\partial_j\bfv\cdot\nabla)\bfv^i-\Delta\bfv\cdot\nabla P\big)
 \\&+
\sum_{j=0}^k D_t^{k-j}\big( 2 \partial^i\bfv\cdot\nabla \partial_i D_t^{j+1}P+\Delta\bfv\cdot\nabla  D_t^{j+1}P\big).
\end{aligned}
\end{equation}

\subsection{The energy sequence}\label{energy seq.-3d}

We begin with the following basic energy identity for the system \eqref{main eq 3d}.
\begin{lemma}\label{energyid3} 
Let $\Omega(t)$ be a domain convected by an incompressible vector field $\bfv$ and $D_t$ be the material derivative, and  let $\Theta, \Psi, G$ be vector valued functions on $\Omega(t)$. Assume $P=0$ on $\partial\Omega(t)$.  Then
1. \begin{equation}\label{sym}
\int_{\Omega(t)}(\nabla P\times \nabla)\times \Theta\cdot\Psi\,dV=\int_{\Omega(t)}(\nabla P\times \nabla)\times \Psi\cdot\Theta\,dV=-\int_{\Omega(t)}P(\partial_i\Theta^j\partial_j\Psi^i-\partial_j\Theta^j\partial_i\Psi^i)\,dV
\end{equation}
2. Let 
 $$D_t^2\Theta -(\nabla P\times\nabla)\times \Theta=G, $$
and $$E_\Theta(t)=\int_{\Omega(t)}\{|D_t\Theta|^2-(\nabla P\times\nabla)\times\Theta\cdot\Theta \}     \,dV.$$
  Then
 \begin{equation}\label{energyide3}\frac {d}{dt}E_\Theta(t)=\int_{\Omega(t)} \{2 D_t\Theta \cdot G- [D_t, (\nabla P\times\nabla)\times]\Theta\cdot\Theta\}    \,dV
\end{equation}
\end{lemma}
\begin{proof}
By \eqref{dtdv}, 
$$
\begin{aligned}
&(\nabla P \times\nabla)\times\Theta\cdot\Psi  =\partial_j\Theta^k \partial_k P\Psi^j -\partial_j P\Psi^j\,\text{div}\Theta\\&=-P\partial_j\Theta^k  \partial_k\Psi^j +\partial_k(P\partial_j\Theta^k  \Psi^j)-P\partial_j\text{div}\Theta\Psi^j -\partial_j P\Psi^j\,\text{div}\Theta\\&=
-P(\partial_j\Theta^k  \partial_k\Psi^j -\text{div}\Theta\text{div}\Psi)+\partial_k(P\partial_j\Theta^k  \Psi^j)-
\partial_j (P\text{div}\Theta\Psi^j),
\end{aligned}
$$
hence \eqref{sym} holds. \eqref{energyide3} is a straightforward  consequence of \eqref{sym}. 
\end{proof}

 Let 
$$E_{D_t^k\bfv}(t)= \int_{\Omega(t)}\{|D_t^{k+1}\bfv|^2-(\nabla P\times\nabla)\times D_t^k\bfv\cdot D_t^k\bfv \}     \,dV$$ 
By Lemma~\ref{energyid3}, 
\begin{equation}\label{dtek3-0}
\frac {d}{dt}E_{D_t^k\bfv} (t)=\int_{\Omega(t)} \{ {2D_t^{k+1}\bfv}\cdot G_k-[D_t, (\nabla P\times\nabla)\times] D_t^k\bfv\cdot D_t^k\bfv\}    \,dV
\end{equation}
We analyze the right hand side of \eqref{dtek3}. We begin with the term 
$$-2\int_{\Omega(t) }D_t^{k+1}\bfv\cdot\nabla D_t^{k+1}P\,dV.$$
Integration by parts yields
\begin{equation}\label{parte1-3d}-2 \int_{\Omega(t) }D_t^{k+1}\bfv\cdot\nabla D_t^{k+1}P\,dV= 2\int_{\Omega(t) }\text{div}D_t^{k+1}\bfv  \,D_t^{k+1}P\,dV,
\end{equation}
because $D_t^{k+1}P=0$ on $\partial\Omega(t)$. We compute, by \eqref{dtd}, that
\begin{equation}\label{parte2-3d}
\text{div} D_t^{k+1}\bfv=\sum_{j=0}^k D_t^{k-j}[\text{div}, D_t]D_t^j\bfv=\sum_{j=0}^k D_t^{k-j}(\partial_i\bfv_l\partial^l D_t^j\bfv_i).
\end{equation}
Substituting \eqref{gk-3d}, \eqref{parte1-3d}-\eqref{parte2-3d} into \eqref{dtek3-0} yields
 \begin{equation}\label{dtek1-3d}
\begin{aligned}
\frac {d}{dt}E_{D_t^k\bfv} (t)&=\int_{\Omega(t)} \{-[D_t, (\nabla P\times\nabla)\times]D_t^k\bfv\cdot D_t^k\bfv\,\}dV\\&
+2\sum_{j=0}^k \int_{\Omega(t)}  D_t^{k+1}P \,D_t^{k-j}(\partial_i\bfv_l\partial^l D_t^j\bfv^i-\partial^l\bfv_l\,\partial_iD_t^j\bfv^i )\,dV\\&
+ 2 \sum_{j=0}^{k-1}  \int_{\Omega(t)}  {D_t^{k+1}\bfv}\cdot D_t^{k-1-j}([D_t,(\nabla P\times\nabla)\times]D_t^j\bfv)\,dV
\\&
+  2\sum_{j=0}^{k-1} \int_{\Omega(t)} {D_t^{k+1}\bfv}\cdot D_t^{k-1-j} \big((\nabla D_t^{j+1}P\times\nabla)\times\bfv \big)\,dV.
\end{aligned}
\end{equation}

The three-dimensional energy identities above contain scalar triple products of gradients, of the form $\nabla f\cdot(\nabla g\times\nabla h)$, which have no counterpart in two dimensions. Their appearance is consistent with the additional quadratic term that remains in the transformed three-dimensional water-wave equation in \cite{wu4}, as discussed in the introduction. In the next section, 
we impose the coplanarity condition \eqref{2d} throughout the time interval under consideration, thereby eliminating these contributions and allowing us to focus on the terms that admit quartic corrections analogous to those in two dimensions. This restriction also avoids lengthy formulas and makes the shared cancellation mechanism more transparent; we do not assert that the coplanarity condition propagates from initial data. Without this restriction, the scalar triple-product contributions can be retained in the evolution identities for both the original and the modified energies.
These unrestricted identities may provide a starting point for studying the long-time effects of genuinely three-dimensional interactions.

\subsection{The quartic integrability of the three dimensional irrotational  water waves that satisfy a coplanarity condition}\label{quartic-3d}

In this section we construct a sequence of energy functionals $\frak E_k(t)$ for the three dimensional irrotational water wave solutions of \eqref{main eq 3d} which is  2-D in nature, that is, in addition to \eqref{main eq 3d}, the velocity field satisfies 
\begin{equation}\label{irrotational}
\text{curl }\bfv=0\qquad\text{in }\Omega(t),
\end{equation}
and for physical quantities $f=D_t^iP \text{ or } D_t^i\bfv_j,  g=D^k_t\bfv_m, h=D^l_t\bfv_n$, $i, k, l$ non-negative integers, $j, m, n\in \{1,2,3\}$,
\begin{equation}\label{2d}
\nabla f\cdot(\nabla g\times\nabla h)=0 \qquad\text{in }\Omega(t),
\end{equation}
so that
$$\frac d{dt} \frak E_k(t)=\text{quintic}.$$
For such flows the simplified product rules \eqref{dtcross1}, \eqref{dtcross2} hold,  and the energy identities \eqref{dtek1-3d} become 
\begin{equation}\label{dtek3}
\begin{aligned}
\frac {d}{dt}E_{D_t^k\barbfv} (t)&=-\int_{\Omega(t)} (\nabla D_t P\times\nabla)\times D_t^k\bfv\cdot D_t^k\bfv\,dV\\&
+2\sum_{j=0}^k \int_{\Omega(t)}  D_t^{k+1}P \,D_t^{k-j}(\partial_i\bfv_l\partial^l D_t^j\bfv^i-\partial^l\bfv_l\,\partial_iD_t^j\bfv^i )\,dV\\&
+ 2 \sum_{j=0}^{k-1}  \int_{\Omega(t)} {D_t^{k+1}\bfv}\cdot D_t^{k-1-j}((\nabla D_t P\times\nabla)\times D_t^j\bfv)\,dV
\\&
+  2\sum_{j=0}^{k-1} \int_{\Omega(t)}  {D_t^{k+1}\bfv}\cdot D_t^{k-1-j} \big((\nabla D_t^{j+1}P\times\nabla)\times\bfv \big)\,dV.
\end{aligned}
\end{equation}
Note that the right-hand side of \eqref{dtek3} is quartic. 
We construct the quartic correction terms similarly to that for the 2d water waves. 
Observe that after repeatedly applying  \eqref{dtcross2},  integration by parts, \eqref{sym} and  the following variations of \eqref{dtcross1}:
$$\begin{aligned}
\partial_i D_t f\partial_j g-\partial_j D_t f\partial_i g&=D_t\big( \partial_i f\partial_j g-\partial_j f\partial_i g\big)
-\partial_i f\partial_j D_t g-\partial_j f\partial_i D_t g\\
2(\partial_i D_t \theta^j\partial_j \theta^i-\partial_j D_t \theta^j\partial_i \theta^i)&=D_t\big( \partial_i \theta^j\partial_j\theta^i-\partial_j \theta^j\partial_i \theta^i\big)
\end{aligned}$$
 the right hand side of \eqref{dtek3} can be written as a linear combination of terms of the following form:
\begin{equation}\label{energyquartic-3d}
\int_{\Omega(t)} D_t^{l+1}P\,D_t^{n}(\partial_i{D_t^{m}\bfv^j}\partial_j {D_t^m\bfv^i}-\partial_j{D_t^m\bfv^j}\partial_i{D_t^m\bfv^i})     \,dV,
\end{equation}
where $0\le l,\, m\le k$,  $0\le n\le k+1-m$, $l+n+2m= 2k$.
That is,
\begin{equation}\label{dtek4}
\begin{aligned}
\frac {d}{dt}E_{D_t^k\barbfv} (t)=\sum_{\substack{0\le l,\, m\le k \\ 0\le n\le k+1-m\\ l+n+2m= 2k}}c_{l,m,n} \int_{\Omega(t)} D_t^{l+1}P\,D_t^{n}(\partial_i{D_t^{m}\bfv^j}\partial_j {D_t^m\bfv^i}-\partial_j{D_t^m\bfv^j}\partial_i{D_t^m\bfv^i})     \,dV
\end{aligned}
\end{equation}
for some $c_{l,m,k}\in \mathbb Z$.
In what follows we explain how to use  \eqref{dtzex1-3d} to rewrite the  term \eqref{energyquartic-3d}  in  the form $\frac d{dt} \text{(quartic terms)+quintic terms}$, and obtain the quintic energy identities. 
\begin{equation}\label{menergy1-3d}
\frac {d}{dt}\big(E_{D_t^k\barbfv} (t)-\text{some quartic terms\big)= quintic terms}.
\end{equation}

Let $\Delta^{-1}$ be defined by 
$$\Delta (\Delta^{-1} f)=f\quad \text{in }\Omega;\qquad \Delta^{-1} f=0\quad\text{on }\partial\Omega.$$
Using  
\eqref{dkp3} and the Green's identity, we rewrite the  term in \eqref{energyquartic-3d}  as 
\begin{equation}\label{energyquartic13d}
\begin{aligned}
&\int_{\Omega(t)} D_t^{l+1}P\,D_t^{n}(\partial_i{D_t^{m}\bfv^j}\partial_j {D_t^m\bfv^i}-\partial_j{D_t^m\bfv^j}\partial_i{D_t^m\bfv^i})     \,dV\\&=
\int_{\Omega(t)} \Delta D_t^{l+1}P\Delta^{-1} \,D_t^{n}(\partial_i{D_t^{m}\bfv^j}\partial_j {D_t^m\bfv^i}-\partial_j{D_t^m\bfv^j}\partial_i{D_t^m\bfv^i})     \,dV
  \\&=
-  2 \int_{\Omega(t)}
 D_t^{l+1}(\partial_k\bfv^s\partial^s\bfv_k-\partial_s\bfv^s\partial^k\bfv_k)
 \Delta^{-1} 
 \,D_t^{n}(\partial_i{D_t^{m}\bfv^j}\partial_j {D_t^m\bfv^i}-\partial_j{D_t^m\bfv^j}\partial_i{D_t^m\bfv^i})     \,dV
 \\&+I_1,
\end{aligned}
\end{equation}
where
\begin{equation}\label{vor-gra-3d}
\begin{aligned}
&I_1=
-2\int_{\Omega(t)} D_t^{l}\big(\partial_k\bfv^s(\partial_s\bfv\cdot\nabla)\bfv^k\big)
\Delta^{-1} \,D_t^{n}(\partial_i{D_t^{m}\bfv^j}\partial_j {D_t^m\bfv^i}-\partial_j{D_t^m\bfv^j}\partial_i{D_t^m\bfv^i})     \,dV\\&+2\sum_{j=0}^{l-1}\int_{\Omega(t)} D_t^{l-1-j}\big( \partial^s\bfv\cdot\nabla \partial_s D_t^{j+1}P     \big)
\Delta^{-1} \,D_t^{n}(\partial_i{D_t^{m}\bfv^j}\partial_j {D_t^m\bfv^i}-\partial_j{D_t^m\bfv^j}\partial_i{D_t^m\bfv^i})     \,dV\\&=\text{quintic}.
 \end{aligned}
\end{equation}
Next we rewrite the first term in the right hand side of \eqref{energyquartic13d} as a sum:
\begin{equation}\label{energyquartic23d}
\begin{aligned}
&   \int_{\Omega(t)}
 D_t^{l+1}(\partial_k\bfv^s\partial^s\bfv_k-\partial_s\bfv^s\partial^k\bfv_k)
 \Delta^{-1} 
 \,D_t^{n}(\partial_i{D_t^{m}\bfv^j}\partial_j {D_t^m\bfv^i}-\partial_j{D_t^m\bfv^j}\partial_i{D_t^m\bfv^i})     \,dV
 \\&=
  \sum_{\tau=0}^{m-1}(-1)^{\tau}
 \int_{\Omega(t)} \big\{D_t^{l+1}(\partial_k\bfv^s\partial^sD_t^\tau\bfv_k-\partial_s\bfv^s\partial^kD_t^\tau\bfv_k)
 \Delta^{-1} 
 \,D_t^{n}(\partial_i{D_t^{m-\tau}\bfv^j}\partial_j {D_t^m\bfv^i}-\partial_j{D_t^{m-\tau}\bfv^j}\partial_i{D_t^m\bfv^i})
 \\&+
   D_t^{l+1}(\partial_k\bfv^s\partial^sD_t^{\tau+1}\bfv_k-\partial_s\bfv^s\partial^kD_t^{\tau+1}\bfv_k)
 \Delta^{-1} 
 \,D_t^{n}(\partial_i{D_t^{m-\tau-1}\bfv^j}\partial_j {D_t^m\bfv^i}-\partial_j{D_t^{m-\tau-1}\bfv^j}\partial_i{D_t^m\bfv^i})
    \big\} \,dV    \\&
    -\sum_{\tau=0}^{m-1}(-1)^{\tau}
 \int_{\Omega(t)} \big\{D_t^{l+1}(\nabla\bfv_k\times\nabla D_t^\tau\bfv^k)
\cdot \Delta^{-1} 
 \,D_t^{n}(\nabla{D_t^{m-\tau}\bfv_j}\times\nabla{D_t^m\bfv^j})
 \\&+
   D_t^{l+1}(\nabla\bfv_k\times\nabla D_t^{\tau+1}\bfv^k)
\cdot \Delta^{-1} 
 \,D_t^{n}(\nabla{D_t^{m-\tau-1}\bfv_j}\times {\nabla D_t^m\bfv^j})
    \big\} \,dV \\&+
    (-1)^{m}\int_{\Omega(t)}D_t^{l+1}(\partial_k\bfv^s\partial^sD_t^m\bfv_k-\partial_s\bfv^s\partial^kD_t^m\bfv_k)
 \Delta^{-1} 
 \,D_t^{n}(\partial_i{\bfv^j}\partial_j {D_t^m\bfv^i}-\partial_j{\bfv^j}\partial_i{D_t^m\bfv^i})\,dV\\&
 -(-1)^{m}\int_{\Omega(t)}D_t^{l+1}(\nabla\bfv_k\times\nabla D_t^{m}\bfv^k)
\cdot \Delta^{-1} 
 \,D_t^{n}(\nabla{\bfv_j}\times {\nabla D_t^m\bfv^j})
     \,dV
  \end{aligned}
\end{equation}
We now apply \eqref{dtzex1-3d}. Observe that for flows satisfying \eqref{2d},  the remainder $\mathcal R_2$  in \eqref{dtzex1-3d} is zero, and for irrotational incompressible flows satisfying \eqref{2d} the remainders $\mathcal R_0$ and $\mathcal R_1$ in \eqref{dtzex1-3d} are quintic. This implies that 
 the right hand side of \eqref{energyquartic23d} can be written as $\frac d{dt}(\text{(quartic)+quintic}$.  This shows that after subtracting appropriate quartic terms from $ E_{D_t^k\barbfv} (t)$ we have 
$$\frac {d}{dt}\big(E_{D_t^k\barbfv} (t)-\text{appropriate quartic terms\big)= quintic terms }.$$

\subsection{Appendixes 2}\label{A2}

\begin{lemma}
 Let $f$, $\theta$ be  real valued functions, and $\Psi$,  $\Theta=(\theta_1,\theta_2,\theta_3)$ be  vector valued functions. We have 
1. \begin{equation}\label{dtd}
[D_t,\partial_j]f= -(\partial_j\bfv\cdot \nabla) f
\end{equation}
2. 
\begin{equation}\label{dtdv}
\big((\partial_1\Theta\cdot \nabla) f, (\partial_2\Theta\cdot \nabla) f, (\partial_3\Theta\cdot \nabla) f\big) =(\nabla f \times\nabla)\times\Theta+\nabla f\,\text{div}\Theta
\end{equation}
3.  
\begin{equation}\label{dtdelta}
\begin{aligned}[D_t,\Delta^{-1}]f&=\Delta^{-1}[\Delta, D_t]\Delta^{-1}f\\
[\Delta,D_t]f&=2\,\partial^j\bfv\cdot\nabla \partial_jf+\Delta\bfv\cdot\nabla f.
\end{aligned}
\end{equation}
4. 
\begin{equation}\label{dtcross0}
\begin{aligned}&D_t\big( \partial_i f\partial_j\theta-\partial_j f\partial_i\theta\big)=
\partial_i D_t f\partial_j\theta-\partial_j D_t f\partial_i\theta+\partial_i f\partial_j D_t\theta-\partial_j f\partial_i D_t\theta\\&+
\nabla\bfv_k \cdot(\nabla f\times\nabla\theta)-\text{div}\bfv (\partial_i f \partial_j\theta-\partial_j f \partial_i\theta)
\end{aligned}
\end{equation}
where $\{i, j, k\}$ forms a positive permutation. 
\begin{equation}\label{dtcross}
\begin{aligned}
D_t\big((\nabla f \times\nabla)\times\Theta\big)&=(\nabla D_t f \times\nabla)\times\Theta+(\nabla f \times\nabla)\times D_t\Theta\\&+\nabla f\cdot\begin{pmatrix}\nabla\theta_3\times\nabla \bfv_2-\nabla\theta_2\times\nabla \bfv_3\\\nabla\theta_1\times\nabla \bfv_3-\nabla\theta_3\times\nabla \bfv_1\\
\nabla\theta_2\times\nabla \bfv_1-\nabla\theta_1\times\nabla \bfv_2
\end{pmatrix}-\textrm{div}\bfv (\nabla f\times\nabla)\times\Theta.
\end{aligned}
\end{equation}

If in addition that $\nabla\bfv_k \cdot(\nabla f\times\nabla\theta_l)=0$, $k, l=1,2,3$, and $\text{div}\bfv=0$, then 
\begin{equation}\label{dtcross1}
D_t\big( \partial_i f\partial_j\theta_l-\partial_j f\partial_i\theta_l\big)=
\partial_i D_t f\partial_j\theta_l-\partial_j D_t f\partial_i\theta_l+\partial_i f\partial_j D_t\theta_l-\partial_j f\partial_i D_t\theta_l
\end{equation}
\begin{equation}\label{dtcross2}
D_t\big((\nabla f \times\nabla)\times\Theta\big)=(\nabla D_t f \times\nabla)\times\Theta+(\nabla f \times\nabla)\times D_t\Theta
\end{equation}
5.
\begin{equation}\label{dtmain3}
[D_t,  D_t^2 -(\nabla P\times \nabla)\times ]\Theta=-(\nabla D_t P\times \nabla)\times \Theta+
\nabla P\cdot\begin{pmatrix}\nabla\theta_2\times\nabla \bfv_3-\nabla\theta_3\times\nabla \bfv_2\\\nabla\theta_3\times\nabla \bfv_1-\nabla\theta_1\times\nabla \bfv_3\\
\nabla\theta_1\times\nabla \bfv_2-\nabla\theta_2\times\nabla \bfv_1
\end{pmatrix}
\end{equation}
6.
\begin{equation}\label{dcross}
 (\nabla f\times\nabla)\cdot(\Theta\times \Psi)= \big((\nabla f\times\nabla)\times \Theta\big)\cdot \Psi- \big ((\nabla f\times\nabla)\times \Psi\big)\cdot \Theta.
\end{equation}
\begin{equation}\label{dcross1}
\big((\nabla f\times\nabla)\times \Theta\big)\times \Psi= \big(\Psi\cdot (\nabla f\times\nabla)\big)\Theta-\psi_j (\nabla f\times\nabla)\theta^j.
\end{equation}
\begin{equation}\label{dcross2}
(\nabla f\times\nabla)\cdot(\theta\Psi)=(\nabla f\times\nabla \theta)\cdot\Psi+\theta(\nabla f\times\nabla)\cdot\Psi
\end{equation}

\end{lemma}
\begin{proof}
\eqref{dtd} is straight forward  from the product rule. Observe that 
\begin{equation}\label{26}
\begin{aligned}
(\nabla f \times\nabla)\times\Theta&=(\partial_2 f\partial_3-\partial_3 f\partial_2, \partial_3 f\partial_1-\partial_1 f\partial_3,\partial_1 f\partial_2-\partial_2 f\partial_1)\times(\theta_1,\theta_2,\theta_3)\\&=
\begin{pmatrix} \partial_3 f\partial_1\theta_3-\partial_1 f\partial_3\theta_3-\partial_1 f\partial_2\theta_2+\partial_2 f\partial_1\theta_2\\ \partial_1 f\partial_2\theta_1-\partial_2 f\partial_1\theta_1-\partial_2f\partial_3\theta_3+\partial_3 f\partial_2\theta_3\\\partial_2 f\partial_3\theta_2-\partial_3 f\partial_2\theta_2-\partial_3 f\partial_1\theta_1+\partial_1 f\partial_3\theta_1
\end{pmatrix}\\&=(\nabla f\cdot\partial_1 \Theta-\partial_1f\text{div}\Theta,\  \nabla f\cdot\partial_2 \Theta-\partial_2f\text{div}\Theta,\ \nabla f\cdot\partial_3 \Theta-\partial_3f\text{div}\Theta)
\end{aligned}
\end{equation}
this proves \eqref{dtdv}.
The first equation in \eqref{dtdelta} is straightforward. The second equation in \eqref{dtdelta} follows from \eqref{dtd} as follows:
$$
\begin{aligned}
[\partial_j\partial^j,D_t]f&= \partial_j[\partial^j,D_t]f+[\partial_j,D_t]\partial^j f\\
&=\partial_j(\partial^j\bfv\cdot\nabla f)+(\partial^j\bfv\cdot\nabla \partial_jf)
\\
&=2(\partial^j\bfv\cdot\nabla \partial_jf)+\Delta\bfv\cdot\nabla f.
\end{aligned}
$$
To prove \eqref{dtcross0}, we  compute
$$
\begin{aligned}&D_t\big( \partial_3 f\partial_1\theta-\partial_1 f\partial_3\theta\big)=
\partial_3 D_t f\partial_1\theta-\partial_1 D_t f\partial_3\theta+\partial_3 f\partial_1D_t\theta-\partial_1 f\partial_3 D_t\theta\\&+[D_t, \partial_3] f\partial_1\theta-[D_t, \partial_1] f\partial_3\theta+\partial_3 f [D_t,\partial_1]\theta-\partial_1 f[D_t,\partial_3]\theta
\end{aligned}
$$
where
$$\begin{aligned}&[D_t, \partial_3] f\partial_1\theta-[D_t, \partial_1] f\partial_3\theta+\partial_3 f [D_t,\partial_1]\theta-\partial_1 f[D_t,\partial_3]\theta\\&=
-(\partial_3\bfv_j\partial^j) f\partial_1\theta+ (\partial_1\bfv_j\partial^j) f\partial_3\theta-\partial_3 f (\partial_1\bfv_j\partial^j)\theta+\partial_1 f(\partial_3\bfv_j\partial^j)\theta\\&=
-(\partial_3\bfv_2\partial^2f+\partial_3\bfv_3\partial^3f) \partial_1\theta+\partial_1 f(\partial_3\bfv_2\partial^2 \theta+\partial_3\bfv_3\partial^3 \theta)\\&+ (\partial_1\bfv_1\partial^1f+\partial_1\bfv_2\partial^2f) \partial_3\theta-\partial_3 f (\partial_1\bfv_1\partial^1\theta+\partial_1\bfv_2\partial^2\theta)\\&=\partial_3\bfv_2(\partial^1f \partial_2\theta-\partial^2f \partial_1\theta)+\partial_1\bfv_2(\partial^2f \partial_3\theta-\partial^3f \partial_2\theta)\\&+\partial_2\bfv_2(\partial^3f \partial_1\theta-\partial^1f \partial_3\theta)-\text{div}\bfv (\partial^3f \partial_1\theta-\partial^1f \partial_3\theta)\\&=
\nabla\bfv_2\cdot(\nabla f\times\nabla\theta)-\text{div}\bfv (\partial^3f \partial_1\theta-\partial^1f \partial_3\theta).
\end{aligned}
$$
\eqref{dtcross} follows from  \eqref{dtcross0}. \eqref{dtmain3} is a straightforward consequence of \eqref{dtcross} and \eqref{main eq 3d}. \eqref{dcross} is also straightforward: we have
$$\begin{aligned}&(\nabla f\times\nabla)\cdot(\Theta\times \Psi)
\\&=
(\nabla f\times\nabla)_1(\theta_2\psi_3-\theta_3\psi_2)+(\nabla f\times\nabla)_2(\theta_3\psi_1-\theta_1\psi_3)+(\nabla f\times\nabla)_3(\theta_1\psi_2-\theta_2\psi_1)\\&=
\big((\nabla f\times\nabla)\times \Theta\big)\cdot \Psi- \big ((\nabla f\times\nabla)\times \Psi\big)\cdot \Theta.
\end{aligned}
$$
 \eqref{dcross1}, \eqref{dcross2} straightforwardly follows from the definition, we omit the details.

\end{proof}

\begin{lemma}\label{dtchange-3d}
Let $\mathcal P=D_t^2+\mathcal D$, where $\mathcal D=-(\nabla P\times\nabla)\times$, and assume $\text{div}\bf v=0$. We have

1. 
\begin{equation}\label{prep1}
\begin{aligned}
&D_t^2(\partial_i h \partial_j g-\partial_j h \partial_i g)
=2D_t(\partial_i D_t h \partial_j g-\partial_j D_t h \partial_i g)\\&
+(\partial_i  h \partial_j D_t^2 g-\partial_j h \partial_i D_t^2 g-\partial_i D_t^2 {h} \partial_j  g+\partial_j D_t^2 {h} \partial_i  g )\\&-\nabla\bfv_k\cdot(\nabla D_th\times\nabla g)+\nabla\bfv_k\cdot(\nabla h\times\nabla D_t g)+D_t\big(\nabla\bfv_k\cdot(\nabla h\times\nabla g)\big)
\end{aligned}
\end{equation}
where $\{i,j,k\}$ forms a positive permutation.

\begin{equation}\label{prep2}
\begin{aligned}
\partial_k  f^l ((\nabla \partial_l  P\times\nabla)\times q)^k&-\partial_l f^l ((\nabla \partial_k  P\times\nabla)\times q)^k-( (\nabla \partial_k P\times\nabla)\times f)^l \partial_l q^k\\&+( (\nabla \partial_l P\times\nabla)\times f)^l \partial_k  q^k=0
\end{aligned}
\end{equation}
\begin{equation}\label{prep3}
\begin{aligned}
\partial_k  f^l \partial_l ((\nabla  P\times\nabla)\times q)^k&-\partial_l f^l  \partial_k ((\nabla P\times\nabla)\times q)^k-\partial_k( (\nabla  P\times\nabla)\times f)^l \partial_l q^k\\&+\partial_l ( (\nabla P\times\nabla)\times f)^l \partial_k  q^k=-(\nabla P\times\nabla)\cdot(\nabla f^l\times\nabla q_l)+I_{ R}(f,q)
\end{aligned}
\end{equation}
where
\begin{equation}
\begin{aligned}
I_R(f,q)&=\partial_k  f^l  ((\nabla  P\times\nabla)\times (\partial_l q-\nabla q_l))^k-\partial_l f^l   ((\nabla P\times\nabla)\times \partial_k q)^k\\&-( (\nabla  P\times\nabla)\times (\partial_k f-\nabla f_k))^l \partial_l q^k+( (\nabla P\times\nabla)\times \partial_l  f)^l \partial_k  q^k.
\end{aligned}
\end{equation}

\begin{equation}\label{prep4}
\begin{aligned}
&\nabla  f_l \times \nabla ((\nabla  P\times\nabla)\times q)^l-\nabla( (\nabla  P\times\nabla)\times f)^l \times\nabla q_l
\\&=(\nabla  P\times\nabla)(\partial_k f^l\partial_l q^k-\partial_l f^l\partial_k q^k)+II_R(f,q)
 \end{aligned}
\end{equation}
where
\begin{equation}\label{prep5}
\begin{aligned}
II_R(f,q)&=-(\nabla f^l\cdot(\nabla P\times\nabla))\partial_l q-
(\nabla q^l\cdot(\nabla P\times\nabla))\partial_l f+(\nabla  P\times\nabla)(\partial_l f^l\partial_k q^k)
\\&+ \nabla  f_l \times\big(\nabla P\text{div}\partial^lq+\partial^lq_j\nabla(\partial^j P)-\nabla(\partial^j q_j\partial^l P)\big)\\&+\nabla  q_l \times\big(\nabla P\text{div}\partial^lf+\partial^lf_j\nabla(\partial^j P)-\nabla(\partial^j f_j\partial^l P)\big)
 \end{aligned}
\end{equation}

2. \begin{equation}\label{dtzex1-3d}
\begin{aligned}
\frac d{dt}&\big(\int_{\Omega(t)}\big\{(\partial_k f^l \partial_l D_t q^k-\partial_l f^l \partial_k D_t q^k-\partial_k D_t f^l \partial_l q^k+\partial_l D_t f^l \partial_k  q^k)\Delta^{-1} (\partial_i h^j \partial_j g^i-\partial_j h^j \partial_i g^i)\\&+( \partial_k f^l \partial_l  q^k-\partial_l f^l \partial_k q^k  )\Delta^{-1} D_t( \partial_i h^j \partial_j g^i-\partial_j h^j \partial_i g^i  )\big\}\,dV\\&
-\int_{\Omega(t)}\big\{(\nabla f_l \times\nabla D_t q^l-  \nabla D_t f^l \times\nabla  q_l )\cdot\Delta^{-1} (
  \nabla h_j \times\nabla g^j)\\&+( \nabla f_l \times\nabla  q^l  )\cdot\Delta^{-1} D_t(  \nabla h_j \times\nabla g^j   )\big\}\,dV\big)\\&
   =2\int_{\Omega(t)}\big\{( \partial_k f^l \partial_l D_t q^k-\partial_l f^l \partial_k D_t q^k   )\Delta^{-1}D_t (   \partial_i h^j \partial_j g^i-\partial_j h^j \partial_i g^i  )\\&+
    ( \partial_k f^l \partial_l  q^k-\partial_l f^l \partial_k q^k   )\Delta^{-1} D_t(
    \partial_i D_t h^j \partial_j g^i-\partial_j D_t h^j \partial_i g^i 
   )\big\}\,dV\\&
-  2 \int_{\Omega(t)}\big\{(\nabla f_l \times\nabla D_t q^l )\cdot\Delta^{-1} D_t( \nabla h_j \times\nabla g^j)\\&+( \nabla f_l \times\nabla  q^l  )\cdot\Delta^{-1} D_t(  \nabla D_t h_j \times\nabla g^j   )\big\}\,dV\\&+\mathcal R_0+\mathcal R_1+\mathcal R_2
\end{aligned}
\end{equation}
where
\begin{equation}
\begin{aligned}
\mathcal R_0&=
   \int_{\Omega(t)}\big\{(\partial_k f^l \partial_l(\mathcal P q)^k -\partial_l f^l \partial_k(\mathcal P q)^k  
-\partial_k (\mathcal P f)^l \partial_l q^k +\partial_l (\mathcal Pf)^l \partial_k q^k  
)\Delta^{-1} (\partial_i h^j \partial_j g^i-\partial_j h^j \partial_i g^i
)
\\&+(\partial_k f^l \partial_l  q^k-\partial_l f^l \partial_k q^k  )\Delta^{-1} ( \partial_i h^j \partial_j (\mathcal P g)^i-\partial_j h^j \partial_i (\mathcal P g)^i - \partial_i (\mathcal Ph)^j \partial_j g^i+\partial_j (\mathcal P h)^j \partial_i g^i 
)\big\}\,dV
\\&
-\int_{\Omega(t)}\big\{(\nabla f_l \times\nabla (\mathcal P q)^l-  \nabla (\mathcal P f)^l \times\nabla  q_l )\cdot\Delta^{-1} (
  \nabla h_j \times\nabla g^j)\\&+( \nabla f_l \times\nabla  q^l  )\cdot\Delta^{-1} (  \nabla h_j \times\nabla (\mathcal Pg)^j  -  \nabla (\mathcal Ph)_j \times\nabla g^j  )\big\}\,dV
\\&
-\int_{\Omega(t)}( \nabla f_l \times\nabla  q^l )\cdot[\mathcal D, \Delta^{-1} ]( \partial_i h^j \partial_j g^i-\partial_j h^j \partial_i g^i )\,dV
\\&
-\int_{\Omega(t)}( \partial_k f^l \partial_l  q^k-\partial_l f^l \partial_k q^k )[\mathcal D, \Delta^{-1} ]\cdot( \nabla h_j \times\nabla g^j )\,dV
\\&+
\int_{\Omega(t)}\big\{(\partial_k f^l \partial_l D_t q^k-\partial_l f^l \partial_k D_t q^k-\partial_k D_t f^l \partial_l q^k+\partial_l D_t f^l \partial_k  q^k)[D_t, \Delta^{-1} ](\partial_i h^j \partial_j g^i-\partial_j h^j \partial_i g^i)\\&+( \partial_k f^l \partial_l  q^k-\partial_l f^l \partial_k q^k  )[D_t, \Delta^{-1}] D_t( \partial_i h^j \partial_j g^i-\partial_j h^j \partial_i g^i  )\big\}\,dV\\&
-\int_{\Omega(t)}\big\{(\nabla f_l \times\nabla D_t q^l-  \nabla D_t f^l \times\nabla  q_l )\cdot[D_t, \Delta^{-1}] (
  \nabla h_j \times\nabla g^j)\\&+( \nabla f_l \times\nabla  q^l  )\cdot[D_t, \Delta^{-1}] D_t(  \nabla h_j \times\nabla g^j   )\big\}\,dV
  \end{aligned}
\end{equation}
\begin{equation}
\begin{aligned}
\mathcal R_1&=
   \int_{\Omega(t)}\big\{I_R(f,q)\Delta^{-1} (\partial_i h^j \partial_j g^i-\partial_j h^j \partial_i g^i
)
+(\partial_k f^l \partial_l  q^k-\partial_l f^l \partial_k q^k  )\Delta^{-1} I_R(h,g)\big\}\,dV
\\&
-\int_{\Omega(t)}\big\{II_R(f,q)\cdot\Delta^{-1} (
  \nabla h_j \times\nabla g^j)+( \nabla f_l \times\nabla  q^l  )\cdot\Delta^{-1} II_R(h,g)\big\}\,dV
\end{aligned}
\end{equation}
$$
\begin{aligned}\mathcal R_2&=\int_{\Omega(t)}\big\{\nabla \bfv_m \cdot (\nabla f^l \times\nabla D_t q^k-\nabla D_t f^l \times\nabla q^k)\Delta^{-1} (\partial_i h^j \partial_j g^i-\partial_j h^j \partial_i g^i)
\\&+\nabla \bfv_m \cdot (\nabla f^l \times\nabla  q^k)\Delta^{-1} D_t( \partial_i h^j \partial_j g^i-\partial_j h^j \partial_i g^i  )
\\&+( \partial_k f^l \partial_l  q^k-\partial_l f^l \partial_k q^k  )\Delta^{-1} \big(D_t(\nabla\bfv_n\cdot( \nabla h^j \times\nabla g^i ))-\nabla\bfv_n\cdot( \nabla D_t h^j \times\nabla g^i )+\nabla\bfv_n\cdot( \nabla h^j \times\nabla D_t g^i )\big)\big\}\,dV\\&
-\int_{\Omega(t)}\big\{\big(\nabla\bfv\cdot(\nabla f_l \times\nabla D_t q^l-  \nabla D_t f^l \times\nabla  q_l )\big)\cdot\Delta^{-1} (
  \nabla h_j \times\nabla g^j)
  \\&+\big(\nabla\bfv\cdot( \nabla f_l \times\nabla  q^l  )\big)\cdot\Delta^{-1} D_t(  \nabla h_j \times\nabla g^j   )
  \\&+( \nabla f_l \times\nabla  q^l  )\cdot\Delta^{-1} \big(D_t(\nabla\bfv\cdot( \nabla h^j \times\nabla g^i ))-\nabla\bfv\cdot( \nabla D_t h^j \times\nabla g^i )+\nabla\bfv\cdot( \nabla h^j \times\nabla D_t g^i )\big)
 \big\}\,dV
\end{aligned}$$

\end{lemma}
\begin{proof}
\eqref{prep1} straight forwardly follows from the product rule and \eqref{dtcross0}. We prove  \eqref{prep2}-\eqref{prep4} by \eqref{dtdv}, \eqref{dcross} and \eqref{dcross1}.  We have
$$(\nabla \partial_l P\times\nabla)\times q)^k=\partial^k q\cdot\nabla \partial_l P-\partial^k\partial_l P\partial_j q^j,$$
 so
 $$
\begin{aligned}
&\partial_k  f^l ((\nabla \partial_l  P\times\nabla)\times q)^k-\partial_l f^l ((\nabla \partial_k  P\times\nabla)\times q)^k\\&-( (\nabla \partial_k P\times\nabla)\times f)^l \partial_l q^k+( (\nabla \partial_l P\times\nabla)\times f)^l \partial_k  q^k\\&=\partial_k  f^l(\partial^k q_j\partial^j \partial_l P-\partial^k\partial_l P\partial_j q^j)-\partial_l f^l  (\partial^k q_j\partial^j \partial_k P-\partial^k\partial_k P\partial_j q^j)\\&
-(\partial^l f_j\partial^j \partial_k P-\partial^l\partial_k P\partial_j f^j)     \partial_l q^k+
(\partial^l f_j\partial^j \partial_l P-\partial^l\partial_l P\partial_j f^j)\partial_k  q^k\\&=0,
\end{aligned}
$$
therefore
$$
\begin{aligned}
&\partial_k  f^l \partial_l ((\nabla  P\times\nabla)\times q)^k-\partial_l f^l  \partial_k ((\nabla P\times\nabla)\times q)^k\\&-\partial_k( (\nabla  P\times\nabla)\times f)^l \partial_l q^k+\partial_l ( (\nabla P\times\nabla)\times f)^l \partial_k  q^k\\&=\partial_k  f^l  ((\nabla  P\times\nabla)\times \partial_l q)^k-\partial_l f^l   ((\nabla P\times\nabla)\times \partial_k q)^k\\&-( (\nabla  P\times\nabla)\times \partial_k f)^l \partial_l q^k+( (\nabla P\times\nabla)\times \partial_l  f)^l \partial_k  q^k:=I,
\end{aligned}
$$
and by \eqref{dcross},
$$
\begin{aligned}
I&=-(\nabla  P\times\nabla)\cdot(\nabla f^l\times\nabla q_l)\\&+\partial_k  f^l  ((\nabla  P\times\nabla)\times (\partial_l q-\nabla q_l))^k-\partial_l f^l   ((\nabla P\times\nabla)\times \partial_k q)^k\\&-( (\nabla  P\times\nabla)\times (\partial_k f-\nabla f_k))^l \partial_l q^k+( (\nabla P\times\nabla)\times \partial_l  f)^l \partial_k  q^k.
\end{aligned}
$$
This proves \eqref{prep2} and \eqref{prep3}-\eqref{prep3}. 
Now by \eqref{dtdv},
$$((\nabla P\times\nabla)\times q)^l= \partial^lq_j\partial^j P-\partial^j q_j\partial^l P,$$
so
$$
\begin{aligned}&\nabla\big(((\nabla P\times\nabla)\times q)^l\big)=\nabla (\partial^lq_j)\partial^j P+ \partial^lq_j\nabla(\partial^j P)-\nabla(\partial^j q_j\partial^l P)\\&=(\nabla P\times\nabla)\times \partial^l q+\nabla P\text{div}\partial^lq+\partial^lq_j\nabla(\partial^j P)-\nabla(\partial^j q_j\partial^l P),
\end{aligned}
$$
by \eqref{dcross1}, we get
\begin{equation}
\begin{aligned}
&\nabla  f_l \times \nabla ((\nabla  P\times\nabla)\times q)^l-\nabla( (\nabla  P\times\nabla)\times f)^l \times\nabla q_l
\\&=(\nabla  P\times\nabla)(\partial_k f^l\partial_l q^k)-(\nabla f^l\cdot(\nabla P\times\nabla))\partial_l q-
(\nabla q^l\cdot(\nabla P\times\nabla))\partial_l f
\\&+ \nabla  f_l \times\big(\nabla P\text{div}\partial^lq+\partial^lq_j\nabla(\partial^j P)-\nabla(\partial^j q_j\partial^l P)\big)\\&+\nabla  q_l \times\big(\nabla P\text{div}\partial^lf+\partial^lf_j\nabla(\partial^j P)-\nabla(\partial^j f_j\partial^l P)\big)
 \end{aligned}
\end{equation}
This proves \eqref{prep4}-\eqref{prep5}. 

\eqref{dtzex1-3d} follows straightforwardly from \eqref{dtcross0}, \eqref{prep1}-\eqref{prep4}, \eqref{dcross2} and integration by parts. We omit the details.

\end{proof}

\end{document}